\documentclass[11pt]{article}

\usepackage{amssymb,amsthm,amsmath,hyperref,txfonts}
\usepackage{color}
\usepackage{graphicx,float}
\usepackage{indentfirst}
\usepackage{amsxtra}
\numberwithin{equation}{section}

\newtheorem{thm}{Theorem}[section]
\newtheorem{lem}{Lemma}[section]
\newtheorem{cor}{Corollary}[section]
\newtheorem{prop}{Proposition}[section]
\newtheorem{rem}{Remark}[section]

\newcommand{\beq}{\begin{eqnarray}}
\newcommand{\eeq}{\end{eqnarray}}
\newcommand{\beqno}{\begin{eqnarray*}}
\newcommand{\eeqno}{\end{eqnarray*}}
\newcommand{\be}{\begin{equation}}
\newcommand{\ee}{\end{equation}}
\theoremstyle{definition}
\newtheorem{defn}{Definition}[section]

\allowdisplaybreaks

\begin{document}
\title{\bf Large time behavior of weak solutions to the  inhomogeneous  Navier-Stokes-Vlasov equations on the three-dimensional torus}
\author{ Yunfei Su $^{1}$\thanks{E-mail:
		suyfmath1003@163.com},\ \ 
	Lei Yao$^{2}$\thanks{ E-mail:
		yaolei1056@hotmail.com  (Corresponding
		author)}\ \ 
	\\
	\textit{\small
		1. School of Mathematics, North University of China, Taiyuan  030051, P.R. China} \\
	\textit{\small 2.
		School of Mathematics and Statistics, Northwestern Polytechnical University, Xi'an 710129, P.R. China }}
\date{}
\maketitle
\begin{abstract}
We study the inhomogeneous incompressible Navier--Stokes--Vlasov equations
with constant drag coefficient on the three-dimensional torus. When the  fluid
density is sufficiently close to a positive constant in $L^\infty$, and both the  initial
modulated energy and velocity perturbation are appropriately small, we construct a global finite-energy
weak solution whose modulated energy time decays exponentially. The particle
distribution function approaches a translating monokinetic state in $W_{1}$, and the fluid
density converges exponentially in $\dot H^{-1}$ in the frame moving with the
common limiting velocity $U_{\infty}$. Besides, to simplify the long-time behavior analysis, we introduce a Galilean transformation that eliminates the nonzero common limiting velocity $U_{\infty}$ while preserving the relative fluid-particle velocity and coupling structure.

\vspace{4mm}


\end{abstract}

\section{Introduction}
The fluid-particle system is applied to  various industrial application, such as sprays or aerosols, sedimentation, waste water treatment, chemical engineering(see \cite{Caflisch1983,Williams1958,Williams1985}) and so on. This system of nonlinear PDEs describes the transport of small particle immerged within an inhomogeneous incompressible fluid. In this paper, we consider the inhomogeneous incompressible Navier-Stokes-Vlasov equations in $\mathbb{R}^{+}\times\mathbb{T}^{3}\times\mathbb{R}^{3}$:
\begin{equation}\label{T-eq1.1}
\left\{
\begin{array}{l}
\partial_{t}f+v\cdot\nabla_{x}f+\mathrm{div}_{v}((u-v)f)=0,\\
\partial_{t}\rho+\mathrm{div}_{x}(\rho u)=0,\\
\partial_{t}(\rho u)+\mathrm{div}_{x}(\rho u\otimes u)+\nabla_{x}p-\Delta_{x} u
=\int_{\mathbb{R}^{3}}(v-u)f~\mathrm{d}v,\\
\mathrm{div}_{x}u=0,
\end{array}
\right.
\end{equation}
where $t\in\mathbb{R}^{+}$ is the time variable, $x\in \mathbb{T}^{3}$ is the spatial variable,  $v\in \mathbb{R}^{3}$ is the velocity of the particles. The cloud of particle  is described by its distribution function $f(t,x,v )$ on the phase space $\mathbb{T}^{3} \times \mathbb{R}^{3}$ at time $t\in\mathbb{R}^{+}$, the fluid is modeled by its density
$\rho(t,x)\geq0$, velocity field $u(t,x)$ and pressure $p(t,x)$.
The coupling is made of a drag term in the Vlasov equation $\eqref{T-eq1.1}_{1}$, and of a source term in the inhomogeneous incompressible Navier--Stokes equation $\eqref{T-eq1.1}_{2}$-$\eqref{T-eq1.1}_{4}$, called the Brinkman force, which is used to describe the exchange of momentum between the particles and the fluid.
The system $\eqref{T-eq1.1}$ subjects to the following initial conditions:
\begin{align}\label{T-ini1.1}
&f(0,x,v)=f_{0}(x,v)\geq 0,\qquad \rho(0,x)=\rho_{0}(x)>0,\qquad  u(0,x)=u_{0}(x).
\end{align} 
Besides, setting
\begin{equation*}
n_{f}(t,x):=\int_{\mathbb{R}^{3}}f(t,x,v)~\mathrm{d}v,\qquad j_{f}(t,x):=\int_{\mathbb{R}^{3}}vf(t,x,v)~\mathrm{d}v.
\end{equation*} 
And
\begin{equation*}
M_{f}:=\int_{\mathbb{T}^{3}\times\mathbb{R}^{3}}f~\mathrm{d}v\mathrm{d}x,\qquad M_{\rho}:=\int_{\mathbb{T}^{3}}\rho~\mathrm{d}x,\qquad Q:=\int_{\mathbb{T}^{3}}\rho u~\mathrm{d}x+\int_{\mathbb{T}^{3}}j_{f} ~\mathrm{d}x,
\end{equation*} 
which satisfy the following mass and momentum conservation laws:
$$M_f=M_{f_{0}}:=\int_{\mathbb{T}^{3}}n_{f_{0}}~\mathrm{d}x,$$ $$M_\rho=M_{\rho_{0}}:=\int_{\mathbb{T}^{3}}\rho_{0}~\mathrm{d}x,$$ $$Q=Q_{0}:=\int_{\mathbb{T}^{3}}\rho_{0} u_{0}~\mathrm{d}x+\int_{\mathbb{T}^{3}}j_{f_{0}} ~\mathrm{d}x,$$
as well as the energy balance:
\begin{equation}\label{T-energy}
E(t)+\int_{0}^{t}\mathcal{D}(s)~\mathrm{d}s=E(0),
\end{equation}
where the kinetic energy $E(t)$ and the corresponding dissipation $\mathcal{D}(t)$ are defined by
\begin{equation}\label{T-E}
E(t)=\int_{\mathbb{T}^{3}\times\mathbb{R}^{3}}\frac{|v|^{2}}{2}f~\mathrm{d}v\mathrm{d}x+\int_{\mathbb{T}^{3}}\rho\frac{|u|^{2}}{2}~\mathrm{d}x,
\end{equation}
and
\begin{equation}\label{T-D}
\mathcal{D}(t)=\int_{\mathbb{T}^{3}}|\nabla_{x}u|^{2}~\mathrm{d}x+\int_{\mathbb{T}^{3}\times\mathbb{R}^{3}}|v-u|^{2}f~\mathrm{d}v\mathrm{d}x.
\end{equation}

The fluid-particle system has received considerable attention among mathematical scholars during the past decades, which  describes the dynamics of a fluid coupled with dispersed particles. The particle distribution is governed by a kinetic equation and the fluid  is characterized by the Navier-Stokes equations. Due to the strong coupling between the microscopic particle dynamics and the macroscopic fluid motion, the mathematical analysis of such systems presents significant challenges, particularly concerning the global existence, regularity, and large-time asymptotic behavior of solutions. There are many meaning results about the existence of global weak solutions to the fluid-particle system.
For the incompressible Navier-Stokes-Vlasov(-Fokker-Planck) equations, refer to
\cite{ Boudin2009, Boudin2017,  Chae2011,  Hamdache1998,  Wang2015, Yu2013} and references therein.
For the compressible Navier-Stokes-Vlasov-Fokker-Planck equations, Mellet-Vasseur \cite{Mellet2007} proved that global  existence of weak solutions to this system   in
a 3D bounded domain with Dirichlet or reflection boundary conditions.
Global existence result of solutions  to the 1D compressible Navier-Stokes-Vlasov equatons in either spatial periodic domain or
 spatial real line was obtained by Li-Shou  \cite{Li2021}. And furthermore, the same authors consider the existence, uniqueness, and regularity of global weak solutions to 
	1D compressible Navier-Stokes-Vlasov-Fokker-Planck system with density-dependent viscosity and drag force coefficients in \cite{Li2023}.  
Han-Kwan, Miot, Moussa and Moyano  \cite{Han-Kwan2020b} showed the
uniqueness result of weak solutions to the Navier-Stokes-Vlasov system on $\mathbb{T}^{2}$ or $\mathbb{R}^{2}$.  Li and his collaborators \cite{chen2023,Li-Li2021} considered the global existence of weak solutions to 
the Vlasov-Poisson-Fokker-Planck-Navier-Stokes system and
the compressible Navier-Stokes/Vlasov-Fokker-Planck equation with
the local alignment force, respectively. 
As for other related fluid-particle system, we refer to   \cite{Cui2021, Gamba2020, Yao2018} and references therein.
Based on the above related existence
result, the hydrodynamic limit of weak solutions to the fluid-particle model was studied in \cite{Goudon2001,Goudon2004a,Goudon2004,Han-Kwan2022,Mellet2008,Su2023,Su2020}  and references therein. For the hydrodynamic limit of strong solutions to the fluid-partice system,
Wen et al. \cite{Fang2024,Fang2026,Fang-QI2026} considered the hydrodynamic limit  of the incompressible
Navier-Stokes-Vlasov-Fokker-Planck equation in light particles regime and 
in the fine  particles regime, respectively. 
And further Wen et al. \cite{Li-Wen2026} studied the hydrodynamic limit of strong solutions for the incompressible Navier-Stokes-Vlasov-Fokker-Planck equation in light particles regime. Recently, Fang-Wen-Yin \cite{Fang2027} considered the related result of Vlasov-Fokker-Planck/MHD system.

On the other hand, a lot of important progress has been made about the large time behavior of  solutions to the  fluid-particle systems.  
  	For the inhomogeneous Navier-Stokes-Vlasov equations, Choi-Kwon \cite{Choi2015} proved the large time behavior of strong solutions to this system when the initial data
  	is sufficiently small and regular. The large time behavior of global weak solutions to the incompressible  Navier-Stokes-Vlasov equations  was proved on the torus $\mathbb{T}^{3}$ in \cite{Han-Kwan2020},  bounded domain  $\Omega \in\mathbb{R}^{3}$ in \cite{Ertzbischoff2021}, the whole space  $\mathbb{R}^{3}$ in \cite{Han-Kwan2022a},   and even the half-space $\mathbb{R}_{+}^{3}$ in \cite{Ertzbischoff2021b}. And later, Su-Wu-Yao-Zhang	\cite{Su2024} established the large time behavior of weak solutions to the inhomogeneous incompressible Navier-Stokes-Vlasov equations in $\mathbb{R}^{3}$. 
 When the initial density is allowed to vanish,  Li-Shou-Zhang \cite{Li2025} proved the global existence and large-time behaviors of  solutions to the inhomogeneous Navier-Stokes-Vlasov system in $\mathbb{R}^{3}$ with either small initial energy or  large viscosity coefficient. Recently, Danchin-Shou	\cite{Danchin2026} considered the large-time behavior of solutions to  Navier-Stokes-Vlasov equations in two-dimensional periodic domains. 
  	  Danchin \cite{Danchin2026-1} established the existence
  	 and uniqueness of global solutions   with the initial velocity
  	 satisfying Fujita-Kato type assumption, and proved the large time behavior of solutions to Navier-Stokes-Vlasov equations. Recently, Li et al.   
  	 \cite{Li2026,Li2025-6,Li2025-7} considered the global well posedness and large time behavior of classical solutions to the fluid-particle model.
  	For well-posedness results about the Navier-Stokes(Euler)/Vlasov-Fokker-Planck equations, the reader cna refer to
  	\cite{Carrillo2011,Goudon2010,Li2017,Li2022,Mu2020} and so on.
  For other related results to the fluid-particle models, such as the MHD-{V}lasov-{F}okker-{P}lanck equations and   {E}uler-{M}axwell-{V}lasov-{F}okker-{P}lanck equations,  we refer to
   \cite{Jiang2017,Jiang2020} and references therein.

However, up to now, there is no result on the large time behavior  of weak solutions to the inhomogeneous incompressible Navier-Stokes-Vlasov equations in the three-dimensional periodic domain.  This paper will consider the exponential decay of weak solutions to the inhomogeneous incompressible Navier-Stokes-Vlasov equations on $\mathbb{T}^{3}$ under some smallness assumption condition.

In this paper, we normalize the three-dimensional  torus such that $|\mathbb{T}^3| = 1$, and denote the average of a function $h$ over $\mathbb{T}^3$ as
\[
\langle h \rangle := \int_{\mathbb{T}^3} h(x) \, \mathrm{d}x.
\]
We define the average velocities of the fluid and the particles as
\begin{equation}\label{T-a-b}
a(t) := \frac{1}{M_\rho} \int_{\mathbb{T}^3} \rho u \, \mathrm{d}x,
	\qquad
	b(t) := \frac{1}{M_f} \int_{\mathbb{T}^3} j_f \, \mathrm{d}x.
\end{equation}
and then the modulated energy is defined by
\begin{align}\label{T-modulated-1}
\mathcal{H}(t) :=  \frac{1}{2} \int_{\mathbb{T}^3} \rho |u - a|^2 \, \mathrm{d}x
+ \frac{1}{2} \int_{\mathbb{T}^3 \times \mathbb{R}^3} |v - b|^2 f \, \mathrm{d}v\mathrm{d}x+ \frac{1}{2} \frac{M_\rho M_f}{M_\rho + M_f} |a - b|^2.
\end{align}
By direct calculations, one has
\begin{align}\label{T-modulated-2}
\mathcal{H}(t) = \frac{1}{2} \int_{\mathbb{T}^3} \rho |u - U_\infty|^2 \, \mathrm{d}x
+ \frac{1}{2} \int_{\mathbb{T}^3 \times \mathbb{R}^3} |v - U_\infty|^2 f \, \mathrm{d}v\mathrm{d}x,
\end{align} where the nonzero common limiting velocity  $$U_\infty:=\frac{Q}{M_{f}+M_{\rho}}.$$
We take \eqref{T-modulated-2} as the definition also when $M_f=0$.
It satisfies $\mathcal{H}=E-|Q|^2/(2(M_\rho+M_f))$, including for $Q=0$. In particular, the smooth solutions $(f,\rho,u)$ satisfy the balance of modulated energy as follows:
\begin{equation}\label{T-modulated ineq}
\frac{\mathrm{d}}{\mathrm{d}t}\mathcal{H}(t)+\mathcal{D}(t)=0.
\end{equation}

We now give the definition of weak solutions to the  problem \eqref{T-eq1.1}-\eqref{T-ini1.1}.
\begin{defn}\label{T-Def1.1}
	We say that $\left(f(t,x,v),\rho(t,x),u(t,x)\right)$ is  a global weak solution to the problem \eqref{T-eq1.1}-\eqref{T-ini1.1} if for any $T>0$, it satisfies
	\begin{itemize}
		\item $0\leq f\in L^{\infty}(0,T;L^{1}\cap L^{\infty}(\mathbb{T}^{3}\times \mathbb{R}^{3}))$,~ $|v|^{2}f\in L^{\infty}(0,T;L^{1}(\mathbb{T}^{3}\times \mathbb{R}^{3}))$;
		\item $\rho\in C([0,T];L^{p}(\mathbb{T}^{3})),$ for $1\leq p<\infty$ and $0<{\rho}_* \leq \rho(t,x) \leq {\rho}^*<+\infty$ almost everywhere;
		\item $ \sqrt{\rho}u\in L^{\infty}(0,T;L^{2}(\mathbb{T}^{3}));~
		u\in  L^{2}(0,T;H^{1}(\mathbb{T}^{3}))$;
		\item $\eqref{T-eq1.1}$  hold in the sense of distribution;
		\item For almost all $t\geq s\geq 0$, the energy-dissipation inequality holds
		\begin{equation}\label{T-energy-ineq}
		E(t)+\int_{s}^{t}\mathcal{D}(\tau)~\mathrm{d}\tau
		\leq E(s).
		\end{equation}	
	\end{itemize}
\end{defn}
 The main result of this paper is stated as follows.
 \begin{thm}\label{T-main thm}
 Let $q>6$, $\rho_c>0$.
 Assume that
 \begin{align}
  &0\leq f_0\in L^1\cap L^\infty(\mathbb{T}^{3}\times\mathbb{R}^{3}),\quad |v|^2 f_0\in L^1(\mathbb{T}^{3}\times\mathbb{R}^{3}),\quad f_0\in{L^1(\mathbb{R}^{3};L^\infty(\mathbb{T}^{3})) }, \quad 0 \le \mathcal{N}_q < \infty,\\
& 0<{\rho_{*}}\leq\rho_{0}(x) \leq {\rho^*}<\infty,\quad
\quad \operatorname{div} u_0 = 0, \quad u_0 - U_\infty \in B_{4,2}^1(\mathbb{T}^3), \quad
C_{p,r,\nu}\vartheta_0
\leq \frac12, \end{align}
 there exists  sufficiently small  constants $\varepsilon_{*}>0$, $\eta>0$, depending only on $q$, $\mathcal{N}_q $, $N_{0}$, $\rho_{*}$, $\rho^*$, $\rho_{c}$, $R_{0}$ and $\mathbb{T}^{3}$, such that if 
 $\|u_0-U_\infty\|_{B_{4,2}^1(\mathbb{T}^{3})}\leq \eta,~ \mathcal{H}(0)\leq \varepsilon_{*}$
  then for any  global finite-energy weak solutions $(f,\rho,u)$ to the problem \eqref{T-eq1.1}-\eqref{T-ini1.1},  there exists $\lambda>0$ such that
 the following exponential decay holds:
 \[
 \mathcal{H}(t) \le \mathcal{H}(0) e^{-\lambda t},\qquad t\ge0,
 \]
 where
 $$\lambda=\frac{c_0}
 {1+R_0+N_0}.$$
 \end{thm}
 
 \begin{rem}
 	In Theorem \ref{T-main thm}, $c_{0}$  and $R_0$ are defined in \eqref{T-R-c}. Besides,
 	$N_{0}:=2\|f_0\|_{L^1(\mathbb{R}^{3};L^\infty(\mathbb{T}^{3})) }$,
\[
\mathcal{N}_q := \operatorname{ess\,sup}_{x,v} \bigl(1+|v-U_\infty|^q\bigr) f_0(x,v),
\]
and
 \[
\mathcal{H}(0) := \frac12 \int_{\mathbb{T}^3} \rho_0 |u_0-U_\infty|^2~ \mathrm{d}x
+ \frac12 \int_{\mathbb{T}^3\times\mathbb{R}^3} |v-U_\infty|^2 f_0 \,\mathrm{d}v \mathrm{d}x.
\]
And	$\vartheta_0 $ is defined in \eqref{T-a-infty}, which satisfies
\begin{equation*}
\biggl\|1-\frac{\rho_0}{\rho_c}\biggr\|_{L^\infty(\mathbb{T}^{3})} = \vartheta_0,
\qquad C_{p,r,\nu}\|a_\rho\|_{L^\infty((s_0,S)\times\mathbb{T}^3)}=C_{p,r,\nu}\vartheta_0
\leq \frac12. 
\end{equation*}
 \end{rem}
 
 \begin{rem}
 	Unlike the 2D case in \cite{Danchin2026}, smallness of initial energy is required for exponential convergence in 3D, due to the lack of global regularity for large-data solution of Navier--Stokes solutions.
 \end{rem}
 
 \begin{rem}
 The global weak solutions for the problem \eqref{T-eq1.1}-\eqref{T-ini1.1} 
 can refer to Danchin-Shou \cite{Danchin2026} and Wang-Yu \cite{Wang2015}.
 And one can also
 refer to Cui-Yao \cite{Cui2021}, which considered the global existence of weak solutions to the inhomogeneous incompressible Navier-Stokes-Vlasov-Boltzmann equations, thus we omit the proof of global existence
 of weak solutions to the problem \eqref{T-eq1.1}-\eqref{T-ini1.1} here.
 \end{rem}
 

\begin{cor}\label{T-M-cor}
Under the assumptions of Theorem \ref{T-main thm}, for  any  global finite-energy weak solution $(f,\rho,u)$ to the problem \eqref{T-eq1.1}-\eqref{T-ini1.1} with initial data $(f_{0},\rho_{0},u_{0})$,  there exist $n_\infty, \rho_\infty \in L^\infty(\mathbb{T}^3)$ with $n_\infty - M_f,\, \rho_\infty - M_\rho \in \dot{H}^{-1}(\mathbb{T}^3)$ such that
\begin{equation}\label{T-M-cor-2}
	n_\infty(x) = n_{f_0}(x) - \operatorname{div}_{x}\int_0^\infty \big(j_f - n_f U_\infty\big)(s,\,\cdot + U_\infty s)\,\mathrm{d}s,
\end{equation}
\begin{equation}\label{T-M-cor-3}
\rho_\infty(x) = \rho_0(x) - \operatorname{div}_{x}\int_0^\infty \rho\big(u - U_\infty\big)(s,\,\cdot + U_\infty s)\,\mathrm{d}s.
\end{equation}
The integrals converge in $L^2(\mathbb{T}^{3})$ and the equalities hold in distributions. Moreover, for all $t\ge0$,
\begin{equation}\label{T-M-cor-4}
\big\|n_f(t) - n_\infty(\cdot - U_\infty t)\big\|_{\dot{H}^{-1}(\mathbb{T}^{3})} \leq \frac{2\sqrt{2N_{0}\mathcal{H}(0)}}{\lambda}e^{-\frac{\lambda}{2} t},
\end{equation}
\begin{equation}\label{T-M-cor-5}
\big\|\rho(t) - \rho_\infty(\cdot - U_\infty t)\big\|_{\dot{H}^{-1}(\mathbb{T}^{3})} \leq \frac{2\sqrt{2\rho^* \mathcal{H}(0) }}{\lambda}e^{-\frac{\lambda}{2}t},
\end{equation}
and
\begin{equation}\label{T-M-cor-7}
W_1\big(f(t),\, n_\infty(\cdot - U_\infty t) \otimes \delta_{v=U_\infty}\big)
\leq
\left(
\sqrt{2M_f \mathcal{H}(0)} + \frac{\sqrt{2N_{0} \mathcal{H}(0)}}{\lambda}
\right)e^{-\frac{\lambda}{2} t},
\end{equation}
where  $W_1$ is the Wasserstein distances on $\mathbb{T}^{3}\times\mathbb{R}^{3}$.
\end{cor}
	Now, let us sketch the strategy of proving large time behavior of weak solutions to the 3D inhomogeneous incompressible Navier-Stokes-Vlasov equations under some smallness conditions, and explain some main difficulties and techniques involved in the proof. 
	 Firstly, under the assumption condition  $n_f(t)\in L^{3/2}(\mathbb{T}^3)$, we give 
conditional large-time behavior of the modulated energy $	\mathcal{H}(t)$ in \eqref{T-THM-1}.
In Ref. \cite{Danchin2026},
the key point in the two-dimensional case is the control $\int_{\mathbb T^2} n_f |u-\langle u\rangle|^2\,\mathrm{d}x$ by virue of $n_f\in L^1\log L^1$. Indeed, 
 although $H^1(\mathbb T^2)\not\hookrightarrow L^\infty(\mathbb T^2)$ in 2D,
the Trudinger--Moser inequality provides exponential integrability. Since $L^1\log L^1$ is naturally paired with the exponential Orlicz space $\exp L$, one can combine the Trudinger--Moser inequality with the Orlicz--H\"older inequality to obtain
\[
\int_{\mathbb T^2} n_f |u-\langle u\rangle|^2\,\mathrm{d}x
\lesssim
\|n_f\|_{L^1\log L^1(\mathbb T^3)}
\|\nabla u\|_{L^2(\mathbb T^3)}^2.
\]
In three dimensional case, however,  $H^1(\mathbb T^3)\hookrightarrow L^6(\mathbb T^3),$
and  $|u-\langle u\rangle|^2\in L^3(\mathbb T^3)$, therefore the natural dual space is  $L^{3/2}(\mathbb T^3)$, which leads to
\[
\int_{\mathbb T^3}n_f|u-\langle u\rangle|^2\,\mathrm{d}x
\lesssim
\|n_f\|_{L^{3/2}(\mathbb T^3)}
\|\nabla u\|_{L^2(\mathbb T^3)}^2.
\]
Thus, the $L^1\log L^1$-estimate in 2D cannot be directly extended to 3D, then the natural requirement  in 3D is
$n_f(t)\in L^{3/2}(\mathbb{T}^3)$. Noticed that Su-Wu-Yao-Zhang  \cite{Su2024} 
obtained the polynomial decay of weak solutions to the 3D inhomogeneous incompressible Navier-Stokes-Vlasov equations in the whole space under the assumption condition $n_f\in L^{\infty}((0,T)\times\mathbb{T}^3)$,
since there is the lack of Poincar\'{e} inequality on  $\mathbb R^3$,  the authors  use  Fourier-splitting method, the higher regularity estimate of the fluid
velocity $u$ and weighted $L^p(p>3)$ maximal parabolic regularity estimate  to prove it.

 Next,  under a smallness assumption condition on $\|\nabla_{x} u\|_{L^{1}(0,T;L^{\infty}(\mathbb{T}^{3}))}<\delta$,  we state  the straightening change of variables  in velocity $v$, which is introduced by Han-Kwan, Moussa and Moyano \cite{Han-Kwan2020}, to derive crucial estimates of $\|n_{f}\|_{L^{\infty}(\mathbb{T}^{3})}$. Further,  we have
\[
\|n_f(t)\|_{L^{3/2}(\mathbb{T}^{3})}
\leq
\|n_f(t)\|_{L^\infty(\mathbb{T}^{3})}
\leq N_0,
\]
Finally, we use the bootstrap argument to close the
smallness condition $\|\nabla_{x} u\|_{L^{1}(0,T;L^{\infty}(\mathbb{T}^{3}))}<\delta$. To this end, we need to derive the  weighted  maximal parabolic regularity estimate, which is
obtained by the maximal parabolic regularity estimate of the inhomogeneous Navier-Stokes equations under the assumption that  $$	C_{p,r,\nu}\|a_\rho\|_{L^\infty((s_0,S)\times\mathbb{T}^3)}=C_{p,r,\nu}\vartheta_0=C_{p,r,\nu}\left\|1-\frac{\rho_0}{\rho_c}\right\|_{L^\infty(\mathbb{T}^{3})}
\leq \frac12.$$

To avoid unnecessary low-frequency terms caused by {the nonzero common constant velocity} $U_\infty$ in subsequent estimates and simplifies the analysis of long-time behavior.
We perform the Galilean transformation \eqref{T-transform},
by choosing a reference frame moving at the common limiting velocity \(U_\infty\), we eliminate the common limiting velocity  \(U_\infty\) of the  fluid-particle system such that the velocity variables in the system are centered around zero.  For instance, if
$
u(t,x)=U_\infty+w(t,x),
$
where
$
w(t,x)\longrightarrow 0,
$
then the quantity we really need to investigate is the perturbation velocity \(w\), rather than the original velocity \(u\), which always contains the constant  velocity \(U_\infty\).
If we directly  study in the original coordinate frame, this nonzero constant velocity \(U_\infty\) must be handled in all estimates. We therefore seek a new reference frame such that new common limiting velocity is equal to 0.
Since
\[
u(t,x)=w(t,x-U_\infty t)+U_\infty,
\]
we obtain
\begin{align*}
\rho(\partial_tu+u\cdot\nabla_xu)
={}&r(\partial_tw-U_\infty\cdot\nabla_yw+(w+U_\infty)\cdot\nabla_yw)=r(\partial_tw+w\cdot\nabla_yw).
\end{align*}
It can be seen that \(U_\infty\) in the original convection term cancels out completely.
This means that the transformed fluid equations no longer contain the extra convection term arising from the common translational velocity \(U_\infty\).
Similary, 
the common translational velocity
$U_\infty$ disappears from the particle transport operator. And the Galilean transformation preserves the relative velocity between the fluid and particles as well as their coupling structure.
After the transformation, the form of the equations remains unchanged, while the common
limiting velocity becomes zero, the transformed equations are as follows:
\begin{equation*}
\left\{
\begin{array}{l}
\partial_{t}g+z\cdot\nabla_{y}g+\mathrm{div}_{z}((w-z)g)=0,\\
\partial_{t}r+\mathrm{div}_{y}(w r)=0,\\
\partial_{t}(wr)+\mathrm{div}_{x}(r w\otimes w)+\nabla \Pi-\Delta_{y}w
=\int_{\mathbb{R}^{3}}(z-w)g~\mathrm{d}z,\\
\mathrm{div}_{y}w=0,
\end{array}
\right.
\end{equation*}
where $\Pi(t,y)=p(t,y+U_\infty t)$. 
We use the maximal $L^p$--$L^r$ regularity estimate for the standard non-stationary Stokes problem (see \cite{Giga1991}), by using the 
assumption   $	C_{p,r,\nu}\|a_\rho\|_{L^\infty((s_0,S)\times\mathbb{T}^3)}
\leq \frac12$ , we can obtain the maximal parabolic regularity estimates \eqref{T-max-lem-eq2} for the inhomogeneous incompressible Navier-Stokes equations in Lemma \ref{T-max-lem}.
Furthermore, we  give a more detailed derivation of the exponentially weighted
estimate \eqref{T-max-lem-eq4}.
 It is important to note that, after introducing the
	exponential weight, an additional lower-order term   $\mu\widetilde w$ and 	the perturbation term $\alpha
	\left(
	\partial_t\widetilde w+\mu\widetilde w
	\right)$ appear, where  $\widetilde w(t)
	=
	e^{-\mu(t-s_0)}w(t).$
	
In order to get  $L^{1}(1,T;L^{\infty}(\mathbb{T}^{3}))$ estimate of $\nabla w $,  we firstly deduce that, starting from $t=1$, a time-weighted \(L^{5/2}_tL^{5/2}_x\) estimate for \(D^2w\), the corresponding norm is uniformly bounded with
respect to $T$.
Furthermore, togethering with  \eqref{T-H-decay}, we improved the integrability of   $\nabla w$ by  using Gagliardo--Nirenberg inequality.  Next, the convection term gains improved spatial integrability from \(L^{5/2}(\mathbb T^3)\) to \(L^{100/31}(\mathbb T^3)\), due to the enhanced regularity of \(\nabla w\) and the \(L^6\)-control of \(w\). This improvement will be crucial for applying the weighted maximal \(L^p\)-regularity theory with a higher spatial exponent.
By exploiting the improved integrability of the convection term, we obtain an enhanced spatial regularity for the second-order derivatives. More precisely, the weighted maximal regularity estimate yields $\left\|
e^{-\mu t}D^2w
\right\|_
{L^{5/2}(1,T;L^{100/31}(\mathbb T^3))}
\leq C_* ,$
which improves the previous estimate in \(L^{5/2}(1,T;L^{5/2}(\mathbb T^3))\).
Finally, we give  $L^{1}
(1,T;L^{\infty}(\mathbb{T}^{3}))$  estimate of $\nabla w$ in Lemma \ref{T-1-infty}.

\bigbreak

The rest part of this paper is organized as follows. In Section \ref{Tcondition decay}, we give the conditional large-time behavior of the modulated energy $	\mathcal{H}(t)$. Section \ref{T-max parabolic} gives the maximal  parabolic regularity estimate for the  inhomogenous  Navier-Stokes equations. Section \ref{T-bootstrap analysis} give the bootstrap analysis. Finally, we give the convergence of physical quantities in Section \ref{T-conver}.


\section{Conditional large-time behavior of the modulated energy $	\mathcal{H}(t)$}\label{Tcondition decay}

\subsection{Conservation laws and the modulated energy inequality for weak solutions} 
The purpose of this subsection is to establish the conservation of the fluid mass, the particle mass, and the total momentum at the level of weak solutions. These conservation laws are essential for deriving the modulated energy inequality from the usual total energy inequality.

To establish the conservation of the fluid mass, we take a test function depending only on time, namely 
$
\varphi=\varphi(t), 
$ in the continuity equation $\eqref{T-eq1.1}_{2}$.
Since \(\nabla_x\varphi=0\), the weak formulation gives
\[
\begin{aligned}
&\int_0^T
\left(\int_{\mathbb T^3}\rho(t,x)\,\mathrm{d}x\right)
\varphi'(t)\,\mathrm{d}t
+\left(\int_{\mathbb T^3}\rho_0(x)\,\mathrm{d}x\right)
\varphi(0)=0,
\end{aligned}
\]
thus we have
$
\frac{\mathrm{d}}{\mathrm{d}t}\int_{\mathbb T^3}\rho(t,x)\,\mathrm{d}x=0
$
in the sense of distributions. Therefore,
$
	M_\rho(t)=M_\rho(0).
$

Next, we give the  conservation of the particle mass. 
For weak solutions, one cannot directly use the constant function \(1\) as a test function in the velocity variable, since it does not have compact support in \(\mathbb R^3\). We therefore introduce a smooth radial cutoff,
let
$
\chi\in C_c^\infty(\mathbb R^3)
$
satisfy
$
0\leq\chi\leq1,~
\chi(v)=1~\text{for }|v|\leq1,
$
and
$
\chi(v)=0~\text{for }|v|\geq2.
$
For \(L>0\), define
$
\chi_L(v)=\chi\left(\frac vL\right),
$
then
\[
\nabla_v\chi_L(v)
=\frac1L\nabla\chi\left(\frac vL\right),\quad  \text{and}\quad |\nabla_v\chi_L(v)|\leq\frac CL.
\]
Moreover, \(\nabla_v\chi_L\) is supported in the annulus
$
L\leq |v|\leq2L.
$

Testing the kinetic equation $\eqref{T-eq1.1}_{1}$ with \(\chi_L(v)\), together with a smooth test function in time, yields formally
\[
\frac{\mathrm{d}}{\mathrm{d}t}
\int_{\mathbb T^3\times\mathbb R^3}
f\chi_L(v)\,\mathrm{d}v\mathrm{d}x
=
\int_{\mathbb T^3\times\mathbb R^3}
(u-v)\cdot\nabla_v\chi_L(v)f\,\mathrm{d}v\mathrm{d}x,
\]
where
\[
\begin{aligned}
&\left|
\int_{\mathbb T^3\times\mathbb R^3} (u-v)\cdot\nabla_v\chi_L(v)f\,\mathrm{d}v\mathrm{d}x
\right|\leq
\frac CL
\int_{\{|v|\geq L\}}
(|u|+|v|)f\,\mathrm{d}v\mathrm{d}x.
\end{aligned}
\]
Once the integrability of \((|u|+|v|)f\) is established, this error tends to zero as \(L\to\infty\). Since
$
\chi_L(v)\longrightarrow1
~\text{pointwise as }L\to\infty,
$
we obtain
\[
{
	\int_{\mathbb T^3\times\mathbb R^3}
	f(t,x,v)\,\mathrm{d}v\mathrm{d}x
	=
	\int_{\mathbb T^3\times\mathbb R^3}
	f_0(x,v)\,\mathrm{d}v\mathrm{d}x.
}
\]
Thus,
$
M_f(t)=M_f(0).
$

Before removing the velocity cutoff in the kinetic equation, we establish suitable integrability estimates for the particle density and momentum.
Assume that
$
f\in L^\infty((0,T)\times\mathbb T^3\times\mathbb R^3)
$
and that the particle kinetic energy satisfies
\[
\sup_{0\leq t\leq T}
\int_{\mathbb T^3\times\mathbb R^3}
|v|^2f(t,x,v)\,\mathrm{d}v\mathrm{d}x\leq C_T.
\]
For \(\ell=0,1\), introduce the velocity moments
\[
m_\ell(t,x)
=\int_{\mathbb R^3}|v|^\ell f(t,x,v)\,\mathrm{d}v.
\]
For any \(A>0\), splitting the velocity integral into the regions
$
|v|\leq A
~\text{and}~
|v|>A,
$
we obtain
\[
\begin{aligned}
m_\ell
&=\int_{|v|\leq A}|v|^\ell f\,\mathrm{d}v
+\int_{|v|>A}|v|^\ell f\,\mathrm{d}v\leq
C\|f\|_{L^\infty}A^{3+\ell}
+A^{\ell-2}
\int_{\mathbb R^3}|v|^2f\,\mathrm{d}v.
\end{aligned}
\]
Optimizing with respect to \(A\), we balance the two terms:
$C\|f\|_{L^\infty}A^{3+\ell}
=A^{\ell-2}
\int_{\mathbb R^3}|v|^2f\,\mathrm{d}v$, which gives $A^5=\frac{\int_{\mathbb R^3}|v|^2f\,\mathrm{d}v}{\|f\|_{L^\infty}}$, substituting this choice into the previous estimate yields
$$m_\ell\leq C\|f\|^{\frac{2-\ell}{5}}_{L^\infty}\left(\int_{\mathbb R^3}|v|^2f\,\mathrm{d}v\right)^{\frac{3+\ell}{5}}.$$

Taking \(\ell=0\), we obtain
$n_f\leq C\|f\|^{\frac{2}{5}}_{L^\infty}\left(\int_{\mathbb R^3}|v|^2f\,\mathrm{d}v\right)^{\frac{3}{5}}$.
Integrating with respect to \(x\) over \(\mathbb T^3\), we deduce that
\[
\begin{aligned}
\int_{\mathbb T^3}n_f^{5/3}\,\mathrm{d}x
&=
C\|f\|_{L^\infty}^{2/3}
\int_{\mathbb T^3\times\mathbb R^3}
|v|^2f\,\mathrm{d}v\mathrm{d}x,
\end{aligned}
\]
thus,
$
{
	n_f\in L^\infty(0,T;L^{5/3}(\mathbb T^3)).
}
$

Taking \(\ell=1\), we have
$
\int_{\mathbb R^3}|v|f\,\mathrm{d}v\leq C\|f\|^{\frac{1}{5}}_{L^\infty}\left(\int_{\mathbb R^3}|v|^2f\,\mathrm{d}v\right)^{\frac{4}{5}}.
$
Integrating  with respect to \(x\) over \(\mathbb T^3\), we obtain
\[
\begin{aligned}
\int_{\mathbb T^3}|j_f|^{5/4}\,\mathrm{d}x
&\leq
C\|f\|_{L^\infty}^{1/4}
\int_{\mathbb T^3\times\mathbb R^3}
|v|^2f\,\mathrm{d}v\mathrm{d}x,
\end{aligned}
\]
therefore,
$
{
	j_f\in L^\infty(0,T;L^{5/4}(\mathbb T^3)).
}
$

We next show that
\[
{
	\int_0^T\int_{\mathbb T^3\times\mathbb R^3}
	(1+|v|+|u|)f\,\mathrm{d}v\mathrm{d}x\mathrm{d}t<\infty.
}
\]
The integrability of the three terms follows separately.
First, the particle mass and kinetic energy bounds imply
\[
\int_0^T\int_{\mathbb{T}^{3}\times\mathbb{R}^{3}}  f\,\mathrm{d}v\mathrm{d}x\mathrm{d}t<\infty.
\]
Second, by the Cauchy--Schwarz inequality,
\[
\begin{aligned}
\int_{\mathbb{T}^{3}\times\mathbb{R}^{3}}  |v|f\,\mathrm{d}v\mathrm{d}x
&\leq
\left(\int_{\mathbb{T}^{3}\times\mathbb{R}^{3}}  f\,\mathrm{d}v\mathrm{d}x\right)^{1/2}
\left(\int_{\mathbb{T}^{3}\times\mathbb{R}^{3}}  |v|^2f\,\mathrm{d}v\mathrm{d}x\right)^{1/2},
\end{aligned}
\]
hence,
\[
\int_0^T\int_{\mathbb{T}^{3}\times\mathbb{R}^{3}}  |v|f\,\mathrm{d}v\mathrm{d}x\mathrm{d}t<\infty.
\]
Finally, 
\[
\int_{\mathbb{T}^{3}\times\mathbb{R}^{3}} |u|f\,\mathrm{d}v\mathrm{d}x=\int_{\mathbb T^3}|u|n_f\,\mathrm{d}x
\leq
\|u\|_{L^6(\mathbb T^3)}
\|n_f\|_{L^{6/5}(\mathbb T^3)}.
\]
Because \(\mathbb T^3\) has finite measure and
$
n_f\in L^\infty(0,T;L^{5/3}(\mathbb T^3)),
$
we obtain
\[
\begin{aligned}
\int_0^T\int_{\mathbb{T}^{3}\times\mathbb{R}^{3}} |u|f\,\mathrm{d}v\mathrm{d}x\mathrm{d}t
&\leq
C\int_0^T\|u(t)\|_{L^6(\mathbb{T}^{3})}\,\mathrm{d}t\leq
C\sqrt T\|u\|_{L^2(0,T;L^6(\mathbb{T}^{3}))}<\infty.
\end{aligned}
\]

We now use the test function
$
\varphi_L(v)=v\chi\left(\frac vL\right)
$
in the weak kinetic formulation,
then its velocity gradient is
\[
\nabla_v\varphi_L(v)
=
\chi\left(\frac vL\right)I
+\frac1L v\otimes\nabla\chi\left(\frac vL\right).
\]
The first term converges pointwise to \(I\), whereas the second term is supported in
$
L\leq |v|\leq2L.
$
Moreover,
$
\left|
\frac1L v\otimes\nabla\chi\left(\frac vL\right)
\right|\leq C
$
on this annulus.
Thus, the corresponding cutoff error is bounded by
\[
\begin{aligned}
|R_L|
\leq C\int_0^T
\int_{\{|v|\geq L\}}
(|u|+|v|)f\,\mathrm{d}v\mathrm{d}x\mathrm{d}t.
\end{aligned}
\]
Since
$
(|u|+|v|)f
\in L^1((0,T)\times\mathbb T^3\times\mathbb R^3),
$
the absolute continuity of the Lebesgue integral implies
$
R_L\longrightarrow0
~\text{as }L\to\infty.
$
Passing to the limit in the weak kinetic formulation, we obtain 
\begin{equation}\label{T-MOMRNTUM}
\frac{\mathrm{d}}{\mathrm{d}t}
\int_{\mathbb T^3\times\mathbb R^3}
vf\,\mathrm{d}v\mathrm{d}x
=
\int_{\mathbb T^3\times\mathbb R^3}
(u-v)f\,\mathrm{d}v\mathrm{d}x=\int_{\mathbb T^3}(n_fu-j_f)\,\mathrm{d}x.
	\end{equation}
We now turn to the fluid momentum equation. Testing it against constant vectors and integrating over $\mathbb{T}^{3}$,  we obtain
\begin{equation}\label{T-rhou}
\frac{\mathrm{d}}{\mathrm{d}t}
\int_{\mathbb T^3}\rho u\,\mathrm{d}x
=
\int_{\mathbb T^3}(j_f-n_fu)\,\mathrm{d}x.
\end{equation}
Adding \eqref{T-MOMRNTUM} and \eqref{T-rhou}, we find
\[
\begin{aligned}
\frac{\mathrm{d}}{\mathrm{d}t}\bigg(
&\int_{\mathbb T^3}\rho u\,\mathrm{d}x+\int_{\mathbb T^3\times\mathbb R^3}vf\,\mathrm{d}v\mathrm{d}x
\bigg)
=0.
\end{aligned}
\]
Therefore, the total momentum is conserved, i.e.,
$
{
	Q(t)=Q(0).
}
$

Finally, since weak solution satisfies the total energy inequality
\[
E(t)+\int_0^t\mathcal D(s)\,ds
\leq E(0).
\]
 And since $
	\mathcal{H}(t)=E(t)-\frac{|Q|^2}{2(M_\rho+M_f)},
$
from the conservation laws established above,
it follows that
\[
\frac{|Q(t)|^2}{2(M_\rho(t)+M_f(t))}
=
\frac{|Q(0)|^2}{2(M_\rho(0)+M_f(0))}.
\]
Subtracting this same constant from both sides of the total energy inequality, we obtain
$$
	H(t)+\int_0^t\mathcal D(s)\,ds
	\leq H(0).
$$
Therefore, the weak modulated energy inequality follows directly from the total energy inequality and the conservation of the two masses and the total momentum.
For smooth solutions, the corresponding energy balance takes the equality form
\[
\frac{\mathrm{d}}{\mathrm{d}t}H(t)+\mathcal D(t)=0.
\]
For weak solutions, however, one generally obtains the above inequality rather than an equality.

\subsection{Conditional large-time behavior of  $\mathcal{H}(t) $}
\begin{prop}\label{T-decayTHM}
	Let $(f,\rho,u)$ be a global finite-energy weak solutions to the problem \eqref{T-eq1.1}-\eqref{T-ini1.1} such that $0< \rho(t,x)\le \rho^*,$
	and $n_f(t)\in L^{3/2}(\mathbb{T}^3)$
	for almost every $t\ge0$.  Then the following general decay estimate holds:
	\begin{equation}\label{T-THM-1}
	\mathcal H(t)
	\le
	\mathcal H(0)
	\exp\left(
	-c_0
	\int_0^t
	\frac{\mathrm{d}s}
	{1+R_0+\|n_f(s)\|_{L^{3/2}(\mathbb{T}^{3})}}
	\right).
	\end{equation}
where $c_{0}$  and $R_0$ are defined in \eqref{T-R-c}.
\end{prop}

\begin{proof}
Let $a,b$ be as in \eqref{T-a-b}, for any  \(c\in\mathbb{R}^3\), we obtain
$$
\begin{aligned}
\int_{\mathbb{T}^3\times\mathbb{R}^3}
|v-c|^2f\,\mathrm{d}v\mathrm{d}x
={}&
\int_{\mathbb{T}^3\times\mathbb{R}^3}
|v-b|^2f\,\mathrm{d}v\mathrm{d}x
+
2(b-c)\cdot
\int_{\mathbb{T}^3\times\mathbb{R}^3}
(v-b)f\,\mathrm{d}v\mathrm{d}x
\\
&+
|b-c|^2
\int_{\mathbb{T}^3\times\mathbb{R}^3}
f\,\mathrm{d}v\mathrm{d}x,
\end{aligned}
$$
since
$$
\int_{\mathbb{T}^3\times\mathbb{R}^3}
(v-b)f\,\mathrm{d}v\mathrm{d}x=0, 
$$
therefore, we obtain
$$
{
	\int_{\mathbb{T}^3\times\mathbb{R}^3}
	|v-c|^2f\,\mathrm{d}v\mathrm{d}x
	=
	\int_{\mathbb{T}^3\times\mathbb{R}^3}
	|v-b|^2f\,\mathrm{d}v\mathrm{d}x
	+
	M_f|b-c|^2,
}
$$
and further it follows that
$$
\int_{\mathbb{T}^3\times\mathbb{R}^3}
|v-b|^2f\,\mathrm{d}v\mathrm{d}x\leq\int_{\mathbb{T}^3\times\mathbb{R}^3}
|v-c|^2f\,\mathrm{d}v\mathrm{d}x,
$$
in particular, taking \(c=a\), we obtain
	\begin{equation}\label{T-ineq1}
		\int_{\mathbb{T}^3 \times \mathbb{R}^3}  |v - b|^2f~\mathrm{d}v\mathrm{d}x \leq\int_{\mathbb{T}^3 \times \mathbb{R}^3} |v - a|^2 f \, \mathrm{d}v\mathrm{d}x. 
	\end{equation}
By using  H\"{o}lder's inequality, one has
\begin{equation}\label{T-ineq2}
	M_f |a - b|^2 = \frac{1}{M_f} \left| \int_{\mathbb{T}^3 \times \mathbb{R}^3} (a - v)f ~\mathrm{d}v\mathrm{d}x\right|^2 \leq \int_{\mathbb{T}^3 \times \mathbb{R}^3} |a - v|^{2}f ~\mathrm{d}v\mathrm{d}x. 
\end{equation}
	Moreover, since $\frac{M_\rho M_f}{M_\rho + M_f} \leq M_f$, from \eqref{T-modulated-1}, \eqref{T-ineq1}-\eqref{T-ineq2}, we obtain
	\begin{equation}\label{T-ineq2-1}
		\mathcal{H}(t) \leq \frac{1}{2} \int_{\mathbb{T}^{3}} \rho |u - a|^2~\mathrm{d}x + \int_{\mathbb{T}^3 \times \mathbb{R}^3} |v - a|^2 f \, \mathrm{d}v\mathrm{d}x. 
	\end{equation}
	On the other hand,
	\begin{align}\label{T-ineq3}
		\int_{\mathbb{T}^3 \times \mathbb{R}^3} |v - a|^2 f \, \mathrm{d}v\mathrm{d}x &= \int_{\mathbb{T}^3 \times \mathbb{R}^3} f |(v - u) + (u - a)|^2~\mathrm{d}v\mathrm{d}x\nonumber\\
	&\leq 2\int_{\mathbb{T}^3 \times \mathbb{R}^3} |u - v|^2 f \, \mathrm{d}v\mathrm{d}x + 2 \int_{\mathbb{T}^3} n_{f} |u - a|^2 \, \mathrm{d}x, 
	\end{align}
and then using  Cauchy-Schwarz inequality and H\"{o}lder's inequality, one has
\begin{align}\label{T-ineq4}
\int_{\mathbb{T}^3} n_{f} |u - a|^2~\mathrm{d}x &\leq 2 \int_{\mathbb{T}^3} n_{f} |u - \langle u \rangle|^2~\mathrm{d}x + 2 M_f |\langle u \rangle - a|^2 \nonumber\\
&=2 \int_{\mathbb{T}^3} n_{f} |u - \langle u \rangle|^2~\mathrm{d}x + 2 M_f\frac{1}{M_\rho^2} \left| \int_{\mathbb{T}^{3}} \rho (u - \langle u \rangle) \, \mathrm{d}x \right|^2\nonumber\\
&\leq 2 \int_{\mathbb{T}^3} n_{f} |u - \langle u \rangle|^2~\mathrm{d}x +2 M_f\frac{1}{M_\rho} \int_{\mathbb{T}^{3}} \rho |u - \langle u \rangle|^2 \, \mathrm{d}x \nonumber\\
&\leq 2 \|n_{f}\|_{L^{3/2}(\mathbb{T}^{3})} \|u - \langle u \rangle\|_{L^{6}(\mathbb{T}^{3})}^2 + 2 M_f \frac{C_P \rho^*}{M_\rho} \|\nabla u\|_{L^{2}(\mathbb{T}^{3})}^2\nonumber\\
&\leq 2 C_{S}^{2}\|n_{f}\|_{L^{3/2}(\mathbb{T}^{3})} \|\nabla u\|_{L^{2}(\mathbb{T}^{3})}^2 + 2 M_f \frac{C_P \rho^*}{M_\rho} \|\nabla u\|_{L^{2}(\mathbb{T}^{3})}^2,
\end{align}
where \( C_P \) denotes the Poincar\'{e} constant on \( \mathbb{T}^3 \) and \( C_S \) is the three-dimensional Sobolev constant.
 
Besides, for any  \(c\in\mathbb{R}^3\), we have
\begin{align*}
\int_{\mathbb{T}^{3}} \rho |u - c|^2~\mathrm{d}x &=\int_{\mathbb{T}^{3}} \rho |u - a|^2~\mathrm{d}x+\int_{\mathbb{T}^{3}} \rho |a - c|^2~\mathrm{d}x+2(a-c)\cdot\int_{\mathbb{T}^{3}}(u-a)\rho~\mathrm{d}x\\
&=\int_{\mathbb{T}^{3}} \rho |u - a|^2~\mathrm{d}x+|a - c|^2M_{\rho},
\end{align*}
thus, one has
\begin{align*}
\int_{\mathbb{T}^{3}} \rho |u - a|^2~\mathrm{d}x\leq \int_{\mathbb{T}^{3}} \rho |u - c|^2~\mathrm{d}x,
\end{align*}
in particular, taking \(c=\langle u \rangle\), we obtain
\begin{equation}\label{T-U-a}
\int_{\mathbb{T}^{3}} \rho |u - a|^2~\mathrm{d}x \leq \int_{\mathbb{T}^{3}} \rho |u - \langle u \rangle|^2~\mathrm{d}x
\leq \rho^* \| u - \langle u \rangle \|_{L^2(\mathbb{T}^{3})}^2
\leq C_P \rho^* \| \nabla u \|_{L^2(\mathbb{T}^{3})}^2.
\end{equation}
	Substituting \eqref{T-ineq3}-\eqref{T-U-a} into \eqref{T-ineq2-1}, we obtain 
	\[
	\mathcal{H}(t) \leq 2\int_{\mathbb{T}^3 \times \mathbb{R}^3} |u - v|^2 f \, \mathrm{d}v\mathrm{d}x + \left( \frac{1}{2} C_P \rho^* + 4 C_S^2 \|n_{f}\|_{L^{3/2}(\mathbb{T}^{3})} + 4 C_P \rho^* \frac{M_f}{M_\rho} \right) \|\nabla u\|_{L^{2}(\mathbb{T}^{3})}^2, 
	\]
	togethering with \eqref{T-D},  there exists a  constant \( C_0 \geq 1 \) depending only on $\mathbb{T}^{3}$ such that
\begin{equation*}
	\mathcal{H}(t) \leq C_0 \left(1 + R_0 + \|n_f(t)\|_{L^{3/2}(\mathbb{T}^{3})}\right) \mathcal{D}(t),
\end{equation*}
i.e.,
\begin{equation}\label{T-ineq6}
\mathcal{D}(t) \geq \frac{1}{C_0 \left(1 + R_0 + \|n_f(t)\|_{L^{3/2}(\mathbb{T}^{3})}\right)} \mathcal{H}(t),
\end{equation}
	where
	\begin{equation}\label{T-R-c}
	R_0 := \rho^* \left(1 + \frac{M_f}{M_\rho}\right), \qquad c_0:=C_0^{-1}.
	\end{equation}
Finally, using  the Gr\"{o}nwall inequality, we obtain 	\eqref{T-THM-1}. 
\end{proof}

	\subsection{The straightening change of variables}
In this subsection, we firstly define the characteristic curves of the Vlasov equation. Next,  under a smallness condition on $\|\nabla_{x} u\|_{L^{1}(0,T;L^{\infty}(\mathbb{T}^{3}))}$,  we state change of variables in velocity $v$, which is called the straightening change of variables introduced by Han-Kwan, Moussa and Moyano \cite{Han-Kwan2020}, to derive crucial estimates of the zeroth moment  $n_{f}$. Finally,  we derive the  estimate of $\|n_{f}\|_{L^{3/2}(\mathbb{T}^{3})}$.

We firstly give the characteristic curves for the Vlasov equation. 
\begin{defn}
	Given a smooth vector field  $u$ on $\mathbb{R}^{+}\times \mathbb{T}^{3}$, a time $t\in \mathbb{R}^{+}$ and a point $(x,v) \in \mathbb{T}^{3} \times  \mathbb{R}^{3} $, we define the characteristic curves
	$$
	s\in \mathbb{R}^{+} \longmapsto\left(\mathcal{X}(s ; t, x, v), \mathcal{V}(s; t, x, v)\right)\in \mathbb{T}^{3}\times \mathbb{R}^{3},
	$$
	for the Vlasov equation associated with $u$ as the solution to the following ordinary differential equations
	\begin{align}\label{F-char}
	\left\{\begin{aligned}
	\dot{\mathcal{X}}(s ; t, x, v) &= \mathcal{V}(s ; t, x, v), \\
	\dot{\mathcal{V}}(s ; t, x, v) &=\left( u\left(s, \mathcal{X}(s ; t, x, v)\right)-\mathcal{V}(s ; t, x, v)\right), \\
	\mathcal{X}(t ; t, x, v) &=x, \\
	\mathcal{V}(t ; t, x, v) &=v .
	\end{aligned}\right.
	\end{align}	
\end{defn}

Then, by straightening change of variables relative to the velocity variable, namely $v\longmapsto \mathcal{V}(t_{0};t,x,v)$, we define a diffeomorphism in  $v$ as follows.
\begin{lem}\label{T-velo}
	(\cite{Han-Kwan2020}). Fix $\delta>0$ such that $\delta \text{e}^{\delta}<1/9,$ then for any $0\leq t_{0}< t \in \mathbb{R}^{+}$ satisfying
	\begin{equation}\label{T-small-u}
	\|\nabla u\|_{L^{1}(t_{0}, t ; L^{\infty}(\mathbb{T}^{3}))} \leq \delta,
	\end{equation}
	and any $x \in \mathbb{T}^{3}$, the map
	$$
	\Theta_{t, x}: v \longmapsto \mathcal{V}(t_{0};t,x,v),
	$$
	is a $\mathcal{C}^{1}$-diffeomorphism from $\mathbb{R}^{3}$ to itself and satisfies
	$$
	\forall v \in \mathbb{R}^{3}, \quad| \operatorname{det} D_{v} \Theta_{t, x}(v)| \geq \frac{\text{e}^{{3 (t-t_{0})}}}{2}.
	$$
\end{lem}

Next, we give the estimate of the zeroth moment $f$. 
\begin{prop}\label{T-prop-nf}
For any $0\leq t_{0}< t \in \mathbb{R}^{+}$, if \eqref{T-small-u} holds, the following estimate holds
	\begin{equation}\label{T-uni-eqf1}
	\|n_{f}(t)\|_{L^{\infty}(\mathbb{T}^{3})}\leq  2\|f(t_{0})\|_{L^{1}(\mathbb{R}^{3}; L^{\infty}(\mathbb{T}^{3}))}.
	\end{equation}
\end{prop}
\begin{proof}
For any $0\leq t_{0}< t \in \mathbb{R}^{+}$,  by the method of characteristics curve, we obtain
	\begin{equation*}\label{T-uni-f}
	n_{f}(t,x)=\int_{\mathbb{R}^{3}}f(t, x, v)~\mathrm{d}v=\text{e}^{3(t-t_{0})}\int_{\mathbb{R}^{3}} f\Bigl(t_{0},\mathcal{X}(t_{0} ; t, x, v), \mathcal{V}(t_{0} ; t, x, v)\Bigr)~\mathrm{d}v,
	\end{equation*}
	and by the change of variable $w=\mathcal{V}(t_{0} ; t, x, v)$ of Lemma \ref{T-velo}, one has
	\begin{align*}
	|n_{f}(t,x)|\leq& 2\int_{\mathbb{R}^{3}} f\Bigl(t_{0},\mathcal{X}(t_{0} ; t, x, [\Theta_{t, x}]^{-1}(w)), w\Bigr)~\mathrm{d}w\\
	\leq& 2\int_{\mathbb{R}^{3}}\|f(t_{0},\cdot,w)\|_{L^{\infty}(\mathbb{T}^{3})}~\mathrm{d}w=2\|f(t_{0})\|_{L^{1}(\mathbb{R}^{3}; L^{\infty}(\mathbb{T}^{3}))}.
	\end{align*}
\end{proof}

Finally, we give the estimate of  $\|n_{f}\|_{L^{3/2}(\mathbb{T}^{3})}$.
\begin{cor}
	Assume that $f_0(x,v)\in L^1(\mathbb{R}^{3};L^\infty(\mathbb{T}^{3}))$, and there exists $\delta>0$ such that $\delta \text{e}^{\delta}<1/9$ satisfying
\begin{equation}\label{T-nabla u}
	\int_0^\infty \|\nabla u(s)\|_{L^\infty(\mathbb{T}^{3})}\,\mathrm{d}s\leq \delta.
\end{equation}
Then, for all $t\geq 0$,
\begin{equation}\label{T-nf}
\|n_f(t)\|_{L^{3/2}(\mathbb{T}^{3})}
\leq C_{\mathbb{T}^{3}}N_0,
\end{equation}
where 
$
N_0:=2\|f_0\|_{L^1(\mathbb{R}^{3};L^\infty(\mathbb{T}^{3}))}.
$	Therefore, we obtain
	\begin{equation}\label{T-H-decay}
		\mathcal{H}(t)
		\leq
		\mathcal{H}(0)
		\mathrm{e}^{-\lambda t},
		\qquad t\geq 0,
	\end{equation}
	where $\lambda=\frac{c_0}
	{1+R_0+N_0}$.
\end{cor}
\begin{proof}
	By the conservation of mass, Lemma \ref{T-velo},  we have
	\[
	\|n_f(t)\|_{L^{3/2}(\mathbb{T}^{3})}
	\leq
	\|n_f(t)\|_{L^\infty(\mathbb{T}^{3})}
	\leq N_0,
	\]
	and \eqref{T-ineq6} yields
	\[
	\mathcal{D}(t)
	\geq
	\frac{c_0}{1+R_0+N_0}
	\mathcal{H}(t),
	\qquad
	\text{for all }t\geq 0.
	\]
	Substituting this estimate into \eqref{T-modulated ineq} 
	and using the Gr\"{o}nwall inequality,  we obtain \eqref{T-H-decay}.
\end{proof}

\section{The maximal parabolic regularity estimate}\label{T-max parabolic}

 Let $\rho_c>0$ be a fixed reference
density, and define
\begin{equation}\label{T-a-infty}
a_\rho:=1-\frac{\rho}{\rho_c},\qquad
\vartheta_0:=\left\|1-\frac{\rho_0}{\rho_c}\right\|_{L^\infty(\mathbb{T}^{3})},
\end{equation}
then  $\|a_\rho(t)\|_{L^{\infty}(\mathbb{T}^{3})}=\vartheta_0$.  The periodic Besov space used
in this section is defined by real interpolation:
\begin{equation}
B^{2(1-1/p)}_{r,p}(\mathbb{T}^3)
:=(L^r(\mathbb{T}^3),W^{2,r}(\mathbb{T}^3))_{1-1/p,p}.
\end{equation}
In particular, when $r=4$, $p=2$, 
\begin{equation*}
B^{1}_{4,2}(\mathbb{T}^3)
:=(L^4(\mathbb{T}^3),W^{2,4}(\mathbb{T}^3))_{1/2,2}.
\end{equation*}
Equivalently, the $K$-functional norm can be written as
\[
\|h\|_{B^{1}_{4,2}(\mathbb{T}^3)}
\simeq
\|h\|_{L^{4}(\mathbb{T}^3)}+
\left(
\int_0^1
\left[t^{1/2}\|D^2e^{t\Delta}h\|_{L^{4}(\mathbb{T}^3)}\right]^2
\frac{\mathrm{d}t}{t}
\right)^{1/2}.
\]
The standard Besov embedding (see \cite[Chapter 2]{Bahouri2011}) gives
$
B^{1}_{4,2}(\mathbb{T}^3)\hookrightarrow L^\infty(\mathbb{T}^3),
$. Moreover, on a finite measure domain,  we have
$
B^{1}_{4,2}(\mathbb{T}^3)\hookrightarrow B^{1}_{2,2}(\mathbb{T}^3)=H^1(\mathbb{T}^3).
$

\bigbreak
To avoid unnecessary low-frequency terms caused by {the nonzero common velocity} $U_\infty$,
we perform the Galilean transformation
\begin{equation}\label{T-transform}
y=x-U_\infty t,\qquad z=v-U_\infty,
\end{equation}
and define
\begin{equation}\label{T-w-r-g}
w(t,y)=u(t,y+U_\infty t)-U_\infty,\quad r(t,y)=\rho(t,y+U_\infty t), \quad
g(t,y,z)=f(t,y+U_\infty t,z+U_\infty).
\end{equation}
After the transformation, the form of the equations remains unchanged, while the common
limiting velocity becomes zero, the transformed equations are as follows: 
\begin{equation}\label{T-reform-eq1.1}
\left\{
\begin{array}{l}
\partial_{t}g+z\cdot\nabla_{y}g+\mathrm{div}_{z}((w-z)g)=0,\\
\partial_{t}r+\mathrm{div}_{y}(w r)=0,\\
\partial_{t}(wr)+\mathrm{div}_{y}(r w\otimes w)+\nabla \Pi-\Delta_{y}w
=\int_{\mathbb{R}^{3}}(z-w)g~\mathrm{d}z,\\
\mathrm{div}_{y}w=0,
\end{array}
\right.
\end{equation}
where $\Pi(t,y)=p(t,y+U_\infty t)$.
Setting
\begin{equation*}
n_{g}(t,y):=\int_{\mathbb{R}^{3}}g(t,y,z)~\mathrm{d}z,~~~j_{g}(t,y):=\int_{\mathbb{R}^{3}}zg(t,y,z)~\mathrm{d}z,~~~e_{g}(t,y):=\frac{1}{2}\int_{\mathbb{R}^{3}}|z|^{2}g(t,y,z)~\mathrm{d}z.
\end{equation*} 
Next, we always work with the
variables $(y,z)$, and finally transform back to $(x,v)$. Define
\begin{equation}\label{T-Nq}
\mathcal{N}_q
:=\operatorname{ess\,sup}_{x,v}
\left(1+|v-U_\infty|^q\right)f_0(x,v)=\operatorname{ess\,sup}_{y,z}
\left(1+|z|^q\right)g_0(y,z),
\qquad q>6.
\end{equation}
Since $q>6$, for $k=0,1,2,3$ we have
\begin{equation}\label{T-Kk}
K_k
:=\int_{\mathbb{R}^3}|z|^k
\sup_{y\in\mathbb{T}^3}g_0(y,z)\,\mathrm{d}z
\leq C_q\mathcal{N}_q<\infty .
\end{equation}

\subsection{The maximal parabolic regularity estimate} \label{M-regu}
Now we give the maximal parabolic regularity estimate for the inhomogeneous incompressible Navier-Stokes equations. Furthermore, we give  a more detailed derivation of the exponentially weighted	estimate \eqref{T-max-lem-eq4}. 
\begin{lem}\label{T-max-lem}
	Let $1<p,r<\infty$, $\nu=\rho_c^{-1}>0$, and $0\leq s_0<S<\infty.$
	Assume that $w$ satisfies
	\begin{equation}\label{T-max-lem-eq}
	\left\{
	\begin{array}{l}
	\partial_t w-\nu\Delta w=\mathbb{P}G+\mathbb{P}(a_\rho\partial_tw),\\
	\mathrm{div}_{x}w=0,\\
    w(s_0)=w_0,
	\end{array}
	\right.
	\end{equation}
	where $G:=	\rho_c^{-1}F-\frac{\rho}{\rho_c}w\cdot\nabla w$, $F=j_g-n_gw$, $\mathbb{P}$ denotes the Leray projection, and $a_\rho\in L^\infty((s_0,S)\times\mathbb{T}^3)$. 	We assume that $\operatorname{div}w_0=0$ and
$
	G\in L^p(s_0,S;L^r(\mathbb{T}^3)),
	~
	w_0\in B_{r,p}^{2-2/p}(\mathbb{T}^3),
$
	there exists a constant $C_{p,r,\nu}>0$, depending only on
	$p,r,\nu$ and $\mathbb{T}^3$, such that if
	\begin{equation}\label{T-max-lem-eq1}
	C_{p,r,\nu}\|a_\rho\|_{L^\infty((s_0,S)\times\mathbb{T}^3)}
	\leq \frac12,
	\end{equation}
	then
	\begin{equation}\label{T-max-lem-eq2}
	\begin{aligned}
	\|\partial_t w\|_{L^p(s_0,S;L^r(\mathbb{T}^{3}))}
	+\|D^2w\|_{L^p(s_0,S;L^r(\mathbb{T}^{3}))}\leq
	2C_{p,r,\nu}
	\left(
	\|w_0\|_{B^{2-2/p}_{r,p}(\mathbb{T}^{3})}
	+\|G\|_{L^p(s_0,S;L^r(\mathbb{T}^{3}))}
	\right).
	\end{aligned}
	\end{equation}
	If in addition, $S-s_0\leq 1$, then 
	\begin{align}\label{T-max-0-1}
	{
		\|w\|_{L^\infty(s_0,S;B_{r,p}^{2-2/p}(\mathbb{T}^{3}))}
		\lesssim
		\|w_0\|_{B_{r,p}^{2-2/p}(\mathbb{T}^{3})}
		+
		\|G\|_{L^p(s_0,S;L^r(\mathbb{T}^{3}))}.
	}
	\end{align}
	Moreover, suppose that $w_0=0$ and let $\mu>0$,  for any fixed $1<p_0\leq p$,   assume additionally that
$G\in L^{p_0}(s_0,S;L^r(\mathbb{T}^3))$
	and
	\begin{equation}\label{T-max-p0-small}
	C_{p_0,r,\nu}
	\|a_\rho\|_{L^\infty((s_0,S)\times\mathbb{T}^3)}
	\leq \frac12,
	\end{equation}
	then
	\begin{equation}\label{T-max-lem-eq4}
	\begin{aligned}
	&\|e^{-\mu(t-s_0)}\partial_tw\|_{L^{p_{0}}(s_0,S;L^r(\mathbb{T}^{3}))}
	+
	\|e^{-\mu(t-s_0)}D^2w\|_{L^{p_{0}}(s_0,S;L^r(\mathbb{T}^{3}))}
	\leq
	C_{p_0,r,\nu}
	\|G\|_{L^{p_{0}}(s_0,S;L^r(\mathbb{T}^{3}))},
	\end{aligned}
	\end{equation}
	where the constant is independent of $\mu$ and of the length
of the time interval.
\end{lem}

\begin{proof}
We first consider the standard non-stationary Stokes problem
\begin{equation}
\partial_t Z-\nu\Delta Z
=
\mathbb{P}H,
\qquad
Z(s_0)=Z_0, \qquad \mathrm{div}Z=0.
\end{equation}
The standard maximal $L^p$--$L^r$ regularity estimate (see \cite{Giga1991}) gives
\begin{align}\label{T-max}
&\|\partial_t Z\|_{L^p(s_0,S;L^r(\mathbb{T}^{3}))}
+
\|D^2Z\|_{L^p(s_0,S;L^r(\mathbb{T}^{3}))}\leq
C_{p,r,\nu}
\left(
\|Z_0\|_{B_{r,p}^{2-2/p}(\mathbb{T}^{3})}
+
\|H\|_{L^p(s_0,S;L^r(\mathbb{T}^{3}))}
\right).
\end{align}
We  now regard the right-hand side of  \eqref{T-max-lem-eq} as a single forcing term:
$
H=G+a_{\rho}\partial_tw.
$
Applying the standard maximal regularity estimate \eqref{T-max} to  \eqref{T-max-lem-eq}, we obtain
\begin{align*}
&\|\partial_tw\|_{L^p(s_0,S;L^r(\mathbb{T}^{3}))}
+
\|D^2w\|_{L^p(s_0,S;L^r(\mathbb{T}^{3}))}
\nonumber\leq
C_{p,r,\nu}
\left(
\|w_0\|_{B_{r,p}^{2-2/p}(\mathbb{T}^{3})}
+
\|G+a_\rho\partial_tw\|_{L^p(s_0,S;L^r(\mathbb{T}^{3}))}
\right).
\end{align*}
Since $a_\rho\in L^\infty((s_0,S)\times\mathbb{T}^{3})$, we have
\begin{align*}
\|G+a_\rho\partial_tw\|_{L^p(s_0,S;L^r(\mathbb{T}^{3}))}
&\leq
\|G\|_{L^p(s_0,S;L^r(\mathbb{T}^{3}))}
+
\|a_\rho\partial_tw\|_{L^p(s_0,S;L^r(\mathbb{T}^{3}))}\\
&\leq \|G\|_{L^p(s_0,S;L^r(\mathbb{T}^{3}))}
+
\|a_\rho\|_{L^\infty((s_0,S)\times\mathbb{T}^{3})}
\|\partial_tw\|_{L^p(s_0,S;L^r(\mathbb{T}^{3}))},
\end{align*}
therefore,
\begin{align*}
&\|\partial_tw\|_{L^p(s_0,S;L^r(\mathbb{T}^{3}))}
+
\|D^2w\|_{L^p(s_0,S;L^r(\mathbb{T}^{3}))}
\nonumber\\
&\qquad\leq
C_{p,r,\nu}
\left(
\|w_0\|_{B_{r,p}^{2-2/p}(\mathbb{T}^{3})}
+
\|G\|_{L^p(s_0,S;L^r(\mathbb{T}^{3}))}
\right)
+
C_{p,r,\nu}
\|a_\rho\|_{L^\infty((s_0,S)\times\mathbb{T}^{3})}
\|\partial_tw\|_{L^p(s_0,S;L^r(\mathbb{T}^{3}))}.
\end{align*}
Let
\[
X
:=
\|\partial_tw\|_{L^p(s_0,S;L^r(\mathbb{T}^{3}))}
+
\|D^2w\|_{L^p(s_0,S;L^r(\mathbb{T}^{3}))},
\]
since
$
\|\partial_tw\|_{L^p(s_0,S;L^r(\mathbb{T}^{3}))}\leq X,
$
we obtain
\begin{align*}
X
&\leq
C_{p,r,\nu}
\left(
\|w_0\|_{B_{r,p}^{2-2/p}(\mathbb{T}^{3})}
+
\|G\|_{L^p(s_0,S;L^r(\mathbb{T}^{3}))}
\right)
+
C_{p,r,\nu}\|a_\rho\|_{L^\infty((s_{0},S)\times\mathbb{T}^{3})}X,
\end{align*}
by the smallness assumption \eqref{T-max-lem-eq1},
one obtains
\begin{align*}
X
\leq
2C_{p,r,\nu}
\left(
\|w_0\|_{B_{r,p}^{2-2/p}(\mathbb{T}^{3})}
+
\|G\|_{L^p(s_0,S;L^r(\mathbb{T}^{3}))}
\right),
\end{align*}
which is exactly \eqref{T-max-lem-eq2}.

We next prove \eqref{T-max-0-1}.
Assume  that
$
S-s_0\leq1,
$
the standard trace embedding for the maximal regularity space gives
\begin{equation*}
W^{1,p}(s_0,S;L^r(\mathbb{T}^{3}))
\cap
L^p(s_0,S;W^{2,r}(\mathbb{T}^{3}))
\hookrightarrow
C([s_0,S];B_{r,p}^{2-2/p}(\mathbb{T}^{3})),
\end{equation*}
then we have
\begin{align*}
\|w\|_{L^\infty(s_0,S;B_{r,p}^{2-2/p}(\mathbb{T}^{3}))}
\lesssim	\|w_0\|_{B_{r,p}^{2-2/p}(\mathbb{T}^{3})}+
\|\partial_tw\|_{L^p(s_0,S;L^r(\mathbb{T}^{3}))}
+
\|w\|_{L^p(s_0,S;W^{2,r}(\mathbb{T}^{3}))},
\end{align*}
To control the lower-order terms, we use
\[
w(t)=w_0+\int_{s_0}^t\partial_s w(s)\,\mathrm{d}s,
\]
since $S-s_0\leq1$, it follows that
\[
\|w\|_{L^p(s_0,S;L^r(\mathbb{T}^{3}))}
\lesssim
\|w_0\|_{L^r(\mathbb{T}^{3})}
+\|\partial_t w\|_{L^p(s_0,S;L^r(\mathbb{T}^{3}))},
\]
and using \eqref{T-max-lem-eq2}, one has
\begin{align*}
{
	\|w\|_{L^\infty(s_0,S;B_{r,p}^{2-2/p}(\mathbb{T}^{3}))}
	\lesssim
	\|w_0\|_{B_{r,p}^{2-2/p}(\mathbb{T}^{3})}
	+
	\|G\|_{L^p(s_0,S;L^r(\mathbb{T}^{3}))},
}
\end{align*}
which proves \eqref{T-max-0-1}.

Finally, we will prove \eqref{T-max-lem-eq4}. Define $\widetilde w(t)
=
e^{-\mu(t-s_0)}w(t),$
then
\begin{align}\label{T-W-two}
\partial_t w
&=
e^{\mu(t-s_0)}
\left(
\partial_t\widetilde w+\mu\widetilde w
\right),\qquad \Delta w
=
e^{\mu(t-s_0)}\Delta \widetilde w,
\end{align}
substituting \eqref{T-W-two} 
into \eqref{T-max-lem-eq}, 
 we obtain
\begin{align*}
\partial_t\widetilde w
+
\mu\widetilde w
-
\nu\Delta\widetilde w
&=
\mathbb{P}
\left(
e^{-\mu(t-s_0)}G
\right)
+
e^{-\mu(t-s_0)}
\mathbb{P}(a_\rho\partial_t w),
\end{align*}
where 
\begin{align*}
e^{-\mu(t-s_0)}
\mathbb{P}(a_\rho\partial_t w)
&=
\mathbb{P}
\left(
e^{-\mu(t-s_0)}
a_\rho\partial_t w
\right)=\mathbb{P}
\left[
a_\rho
\left(
\partial_t\widetilde w+\mu\widetilde w
\right)
\right],
\end{align*}
therefore, 
 the equation satisfied by $\widetilde w$ as follows
\begin{equation}\label{T-tilde W}
{
	\partial_t\widetilde w
	+
	\mu\widetilde w
	-
	\nu\Delta\widetilde w
	=
	\mathbb{P}
	\left(
	e^{-\mu(t-s_0)}G
	\right)
	+
	\mathbb{P}
	\left[
	a_\rho
	\left(
	\partial_t\widetilde w+\mu\widetilde w
	\right)
	\right].
}
\end{equation}
and $\widetilde w(s_0)=0.$

	We now use the parameter-dependent maximal regularity
estimate for the shifted Stokes operator. More precisely, for
$\mu>0$ and any divergence-free function $z$ satisfying
$z(s_0)=0$, one has
\begin{align}\label{T-shifted-max}
&\|\partial_t z\|_{L^{p_0}(s_0,S;L^r(\mathbb{T}^{3}))}
+\|D^2z\|_{L^{p_0}(s_0,S;L^r(\mathbb{T}^{3}))}
+\mu\|z\|_{L^{p_0}(s_0,S;L^r(\mathbb{T}^{3}))}
\nonumber\\
&\qquad\leq
C_{p_0,r,\nu}
\|\partial_t z+\mu z-\nu\Delta z\|_
{L^{p_0}(s_0,S;L^r(\mathbb{T}^{3}))},
\end{align}
the constant in \eqref{T-shifted-max} is independent of
$\mu>0$ and of the length of the time interval.

Applying \eqref{T-shifted-max} to \eqref{T-tilde W}, we get
\begin{align*}
&\|\partial_t\widetilde w\|_{L^{p_0}(s_0,S;L^r(\mathbb{T}^{3}))}
+\|D^2\widetilde w\|_{L^{p_0}(s_0,S;L^r(\mathbb{T}^{3}))}
+\mu\|\widetilde w\|_{L^{p_0}(s_0,S;L^r(\mathbb{T}^{3}))}\nonumber\\
&\qquad\leq
C_{p_0,r,\nu}
\left(
\|e^{-\mu(t-s_0)}G\|_{L^{p_0}(s_0,S;L^r(\mathbb{T}^{3}))}
\right.
\left.
+\|a_\rho(\partial_t\widetilde w
+\mu\widetilde w)\|_{L^{p_0}(s_0,S;L^r(\mathbb{T}^{3}))}
\right).
\end{align*}
Since
$
e^{-\mu(t-s_0)}\leq1,
$
we have
\begin{equation}\label{T-G}
\|e^{-\mu(t-s_0)}G\|_{L^{p_{0}}(s_0,S;L^r(\mathbb{T}^{3}))}
\leq
\|G\|_{L^{p_{0}}(s_0,S;L^r(\mathbb{T}^{3}))}.
\end{equation}
using the $L^\infty$ bound on $a_\rho$, it follows that
\begin{align}\label{T-tilde W-1}
\|a_\rho
(\partial_t\widetilde w+\mu\widetilde w)\|_{L^{p_0}(s_0,S;L^r(\mathbb{T}^{3}))}
&\leq
\|a_\rho\|_{L^\infty((s_0,S)\times\mathbb{T}^{3})}
\left(
\|\partial_t\widetilde w\|_{L^{p_0}(s_0,S;L^r(\mathbb{T}^{3}))}
+
\mu\|\widetilde w\|_{L^{p_0}(s_0,S;L^r(\mathbb{T}^{3}))}
\right).
\end{align}
	Consequently,
\begin{align*}
&\|\partial_t\widetilde w\|_{L^{p_0}(s_0,S;L^r(\mathbb{T}^{3}))}
+\|D^2\widetilde w\|_{L^{p_0}(s_0,S;L^r(\mathbb{T}^{3}))}
+\mu\|\widetilde w\|_{L^{p_0}(s_0,S;L^r(\mathbb{T}^{3}))}
\\
&\quad\leq
C_{p_0,r,\nu}\|G\|_{L^{p_0}(s_0,S;L^r(\mathbb{T}^{3}))}+
C_{p_0,r,\nu}\|a_\rho\|_{L^\infty((s_0,S)\times\mathbb{T}^{3})}
\left(
\|\partial_t\widetilde w\|_{L^{p_0}(s_0,S;L^r(\mathbb{T}^{3}))}
+\mu\|\widetilde w\|_{L^{p_0}(s_0,S;L^r(\mathbb{T}^{3}))}
\right).
\end{align*}
By the smallness assumption \eqref{T-max-p0-small},
the last term can be absorbed into the left-hand side.
We thus obtain
\begin{align}\label{T-tilde-W-max}
&\|\partial_t\widetilde w\|_{L^{p_0}(s_0,S;L^r(\mathbb{T}^{3}))}
+\|D^2\widetilde w\|_{L^{p_0}(s_0,S;L^r(\mathbb{T}^{3}))}
+\mu\|\widetilde w\|_{L^{p_0}(s_0,S;L^r(\mathbb{T}^{3}))}\leq
2C_{p_0,r,\nu}
\|G\|_{L^{p_0}(s_0,S;L^r(\mathbb{T}^{3}))}.
\end{align}
Finally, recalling that
\[
e^{-\mu(t-s_0)}D^2w=D^2\widetilde w, \qquad e^{-\mu(t-s_0)}\partial_t w
=\partial_t\widetilde w+\mu\widetilde w,
\]
we conclude from \eqref{T-tilde-W-max} that
\begin{align*}
&\|e^{-\mu(t-s_0)}\partial_t w\|_{L^{p_0}(s_0,S;L^r(\mathbb{T}^{3}))}
+\|e^{-\mu(t-s_0)}D^2w\|_{L^{p_0}(s_0,S;L^r(\mathbb{T}^{3}))}\leq
2C_{p_0,r,\nu}
\|G\|_{L^{p_0}(s_0,S;L^r(\mathbb{T}^{3}))}.
\end{align*}
This is precisely the desired estimate \eqref{T-max-lem-eq4}.
\end{proof}
In the followig Lemma, we deduce 
that $n_{g}$, $j_{g}\in L^\infty(0,T;L^\infty(\mathbb{T}^{3}))$  and then $F\in L^2(0,T;L^2(\mathbb{T}^{3}))\cap L^6(0,T;L^{18/5}(\mathbb{T}^{3})) $.

\begin{lem}\label{lem:particle_force_estimate}
	Let $0<T<\infty$, 
	\begin{equation}\label{T-nabla u-0}
	\int_0^T \|\nabla u(s)\|_{L^\infty(\mathbb{T}^{3})}\,\mathrm{d}s\leq \delta, \quad \delta \text{e}^{\delta}<1/9,
	\end{equation}
	and
	\begin{equation}\label{T-Xt}
		X_T := \|w\|_{L^\infty(0,T;H^1(\mathbb{T}^{3}))} + \|\partial_t w\|_{L^2(0,T;L^2(\mathbb{T}^{3}))} + \|D^2 w\|_{L^2(0,T;L^2(\mathbb{T}^{3}))} \le 1,
	\end{equation}
	then there exists a constant $K_*>0$ depending only on $(q,\mathcal{N}_q)$ and independent of $T$, such that
	\begin{equation}\label{T-nf-jf}
		\|n_g\|_{L^\infty(0,T;L^\infty(\mathbb{T}^{3}))} + \|j_g\|_{L^\infty(0,T;L^\infty(\mathbb{T}^{3}))} \le K_*.
	\end{equation}
Furthermore,
	\begin{equation}\label{T-F1}
		\|F\|_{L^2(0,T;L^2(\mathbb{T}^{3}))} \le K_*^{1/2}\mathcal{H}(0)^{1/2},
	\end{equation}
	\begin{equation}\label{T-F2}
	\|F\|_{L^6(0,T;L^{18/5}(\mathbb{T}^{3}))} \le C_*\mathcal{H}(0)^{1/6}.
\end{equation}
\end{lem}
\begin{proof}
Let $(Y(s;t,y,z),Z(s;t,y,z))$ be the characteristics \eqref{F-char} associated with $w$. By the method  of characteristics curve and the mapping $z\mapsto \Gamma_{t,y}(z)=Z(0;t,y,z)=\bar{w}$  of Lemma \ref{T-velo}, one has $$\|n_g\|_{L^\infty(0,T;L^\infty(\mathbb{T}^{3}))} \le 2K_0.$$
For $j_g$, we have
\[
j_g(t,y)=e^{3t}\int_{\mathbb{R}^3} \Gamma_{t,y}^{-1}(\bar{w})
g_0\bigl(Y(0;t,y,\Gamma_{t,x}^{-1}(\bar{w})),\,\bar{w}\bigr)
\bigl|D_z\Gamma_{t,y}^{-1}(\bar{w})\bigr|\mathrm{d}\bar{w}.
\]
By definition of $\Gamma_{t,y}(z)$, we obtain
\[
\bar{w}=e^t\Gamma_{t,y}^{-1}(\bar{w})-\int_0^t e^s w\bigl(s,\,Y(s;t,y,\Gamma_{t,y}^{-1}(\bar{w}))\bigr)\,\mathrm{d}s,
\]
from which we deduce
\[
|\Gamma_{t,y}^{-1}(\bar{w})|\le e^{-t}\biggl[|\bar{w}|+\int_0^t e^s\|w(s)\|_{L^\infty(\mathbb{T}^3)}\mathrm{d}s\biggr],
\]
and therefore
\begin{equation}\label{T-jf}
\|j_g(t)\|_{L^\infty(\mathbb{T}^3)} \le 2e^{-t}K_1 + 2K_0 \int_0^t e^{s-t}\|w(s)\|_{L^{\infty}(\mathbb{T}^3)}\,\mathrm{d}s.
\end{equation}
By the embedding  $H^2(\mathbb{T}^3)\hookrightarrow L^\infty(\mathbb{T}^3)$ and the Cauchy--Schwarz inequality, one has
\begin{align*}\label{T-W}
\sup_{0<t<T}\int_0^t e^{s-t}\|w(s)\|_{L^\infty(\mathbb{T}^{3})}\,\mathrm{d}s
&\le \biggl(\int_0^\infty e^{-2\tau}\,\mathrm{d}\tau\biggr)^{1/2} \|w\|_{L^2(0,T;L^\infty(\mathbb{T}^{3}))} \nonumber\\
&\le C X_T \le C,
\end{align*}
which gives \eqref{T-nf-jf}.
By using the H\"{o}lder  inequality, we have
\begin{align*}
\int_0^T \|F(t)\|_{L^{2}(\mathbb{T}^{3})}^2~\mathrm{d}t
&\leq \|n_g\|_{L^{\infty}(0,T;L^{\infty}(\mathbb{T}^{3}))}\int_0^T\int_{\mathbb{T}^3\times\mathbb{R}^3}|w-z|^2 g\,\mathrm{d}y\mathrm{d}z\mathrm{d}t\\
&\leq 2K_0\int_0^T\int_{\mathbb{T}^3\times\mathbb{R}^3}|w-z|^2 g\,\mathrm{d}y\mathrm{d}z\mathrm{d}t\\
&\leq K_*\mathcal{H}(0),
\end{align*}
which gives \eqref{T-F1}. On the other hand, from \eqref{T-nf-jf}  and $X_T\leq 1$, one has
\[
\|F\|_{L^\infty(0,T;L^6(\mathbb{T}^{3}))}
\leq \|j_g\|_{L^\infty((0,T)\times\mathbb{T}^{3})}+\|n_g\|_{L^\infty((0,T)\times\mathbb{T}^{3})}\|w\|_{L^\infty(0,T;L^6(\mathbb{T}^{3})) }
\leq C_*.
\]
By using the interpolation inequality, one has 
\[
\|F\|_{L^6(0,T; L^{18/5}(\mathbb{T}^{3}))}
\leq \|F\|_{L^2(0,T;L^2(\mathbb{T}^{3}))}^{1/3}\|F\|_{L^\infty(0,T;L^6(\mathbb{T}^{3})) }^{2/3}
\leq C_*\mathcal{H}(0)^{1/6},
\]
which gives \eqref{T-F2}.
\end{proof}

 Next, we close the estimate of $X_{T}$.
\begin{lem}\label{lem:bootstrap_low_order_estimate}
	Under the assumptions of Lemma \ref{lem:particle_force_estimate}, if  $\|w_0\|_{H^1(\mathbb{T}^{3})}$ and $\mathcal{H}(0)$ are sufficiently small, then
	\begin{equation}\label{eq:XT_estimate}
	X_T \leq C_*\big(\|w_0\|_{H^1(\mathbb{T}^{3})} + \mathcal{H}(0)^{1/2}\big)\leq \frac{1}{2}.
	\end{equation}
\end{lem}
\begin{proof}
Noticed that
$\eqref{T-reform-eq1.1}_{3}$ can be written as
\begin{equation}\label{T-RNS}
\partial_t w-\rho_c^{-1}\Delta w
=
\mathbb{P}\left(
\rho_c^{-1}F-\frac{\rho}{\rho_c}w\cdot\nabla w
\right)
+\mathbb{P}(a_\rho\partial_t w),
\qquad
F=j_g-n_gw,
\end{equation}
applying $(p,r)=(2,2)$ estimates from Lemma \ref{T-max-lem} to the equation \eqref{T-RNS}, yields
\begin{align*}
&\|\partial_{t}w\|_{L^{2}(0,T;L^{2}(\mathbb{T}^{3}))}+\|D^2
 w\|_{L^{2}(0,T;L^{2}(\mathbb{T}^{3}))}
\lesssim \|\rho_c^{-1}F-\frac{\rho}{\rho_c}w\cdot\nabla w\|_{L^{2}(0,T;L^{2}(\mathbb{T}^{3}))}+\|w_{0}\|_{H^{1}(\mathbb{T}^{3})}.
\end{align*}		
We set
\[
Y_T:=\|\partial_t w\|_{L^2(0,T;L^2(\mathbb{T}^{3}))}+\|D^2 w\|_{L^2(0,T;L^2(\mathbb{T}^{3}))},
\]
by using \eqref{T-F1}, it follows that
\begin{equation}\label{eq:YT_estimate}
Y_T
\leq
C_*
\left(
\|w_0\|_{H^1(\mathbb{T}^{3})}
+\mathcal{H}(0)^{1/2}
+\|w\cdot\nabla w\|_{L^2(0,T;L^2(\mathbb{T}^{3}))}
\right).
\end{equation}
The interpolation inequality on the torus and the energy inequality gives
\begin{align}\label{eq:converm_estimate-1}
\int_{0}^{T}&\|w\cdot\nabla w\|_{L^{2}(\mathbb{T}^{3})}^2\,\mathrm{d}t\nonumber\\
&\leq C\int_{0}^{T}\|w\|_{L^{6}(\mathbb{T}^{3})}^2\|\nabla w\|_{L^{3}(\mathbb{T}^{3})}^2\,\mathrm{d}t\nonumber\\
&\leq
C\int_{0}^{T}\|w\|_{H^1(\mathbb{T}^{3})}^2\|\nabla w\|_{L^{2}(\mathbb{T}^{3})}\left(\|D^2w\|_{L^{2}(\mathbb{T}^{3})}+\|\nabla w\|_{L^{2}(\mathbb{T}^{3})}\right)\,\mathrm{d}t\nonumber\\
&\leq\varepsilon\int_{0}^{T}\|D^2w\|_{L^{2}(\mathbb{T}^{3})}^2\,\mathrm{d}t+C_\varepsilon\int_{0}^{T}\left(\|w\|_{H^1(\mathbb{T}^{3})}^4+\|w\|_{H^1(\mathbb{T}^{3})}^2\right)
\|\nabla w\|_{L^{2}(\mathbb{T}^{3})}^2\,\mathrm{d}t\nonumber\\
&\leq\varepsilon\|D^2 w\|^{2}_{L^2(0,T;L^2(\mathbb{T}^{3}))}+C_\varepsilon\left(\|w\|_{L^{\infty}(0,T;H^1(\mathbb{T}^{3}))}^4+\|w\|_{L^{\infty}(0,T;H^1(\mathbb{T}^{3}))}^2\right)\int_{0}^{T}
\|\nabla w\|_{L^{2}(\mathbb{T}^{3})}^2\,\mathrm{d}t
\end{align}
Choosing $\varepsilon$ small enough to absorb the
$\|D^2w\|_{L^2_tL^2_x}$ term, and then using $X_T\leq 1$, we obtain
\[
Y_T
\leq
C_*
\left(
\|w_0\|_{H^1(\mathbb{T}^{3})}
+\mathcal{H}(0)^{1/2}
\right).
\]
It remains to recover the $L^\infty H^1$ term contained in $X_T$.
 By using $0<\rho_{*}\leq \rho \leq \rho^*<\infty$ and  \eqref{T-modulated ineq}, one yields
\[
\|w\|_{L^\infty(0,T;L^2(\mathbb{T}^{3}))}
\leq
C_*\mathcal{H}(0)^{1/2}.
\]
On the other hand, 
\[
\begin{aligned}
\|\nabla w(t)\|_{L^{2}(\mathbb{T}^{3})}^2
&=
\|\nabla w_0\|_{L^{2}(\mathbb{T}^{3})}^2
-
2\int_0^t
\langle \partial_s w,\Delta w\rangle\,ds
\\
&\leq
\|\nabla w_0\|_{L^{2}(\mathbb{T}^{3})}^2
+
2\|\partial_t w\|_{L^2(0,T;L^2(\mathbb{T}^{3}))}
\|\Delta w\|_{L^2(0,T;L^2(\mathbb{T}^{3}))},
\end{aligned}
\]
therefore,  we obtain
\[
\|w\|_{L^\infty(0,T;H^1(\mathbb{T}^{3})) }
\leq
C_*
\left(
\|w_0\|_{H^1(\mathbb{T}^{3})}
+\mathcal{H}(0)^{1/2}
\right),
\]
then \eqref{eq:XT_estimate} holds. 
\end{proof}
\section{The bootstrap analysis}\label{T-bootstrap analysis}
In this section, we focus on closing  $L^{1}
(0,T;L^{\infty}(\mathbb{T}^{3}))$ estimate of $\nabla w $. We firstly give $L^{1}
(1,T;L^{\infty}(\mathbb{T}^{3}))$ estimate of $\nabla w $ in Lemma \ref{T-1-infty}. In other words, we want to show that, starting from $t=1$, a time-weighted \(L^{5/2}_tL^{5/2}_x\) estimate for \(D^2w\), the corresponding norm is uniformly bounded with
respect to $T$. 
Furthermore, we improved the integrability of   $\nabla w$ and convection term  $w\cdot\nabla w$ .  
By using the improved integrability of the convection term, we obtain an enhanced spatial regularity for the second-order derivatives. More precisely, the weighted maximal regularity estimate yields $\left\|
e^{-\mu t}D^2w
\right\|_
{L^{5/2}(1,T;L^{100/31}(\mathbb T^3))}
\leq C_* .$ Finally, we  give $L^{1}
(0,1;L^{\infty}(\mathbb{T}^{3}))$ estimate of $\nabla w $ in Lemma \ref{T-0-1}.

The following lemma gives  $L^{1}
(1,T;L^{\infty}(\mathbb{T}^{3}))$ estimate of $\nabla w $.
\begin{lem}\label{T-1-infty}
	Under the assumptions of Lemmas \ref{lem:particle_force_estimate}--\ref{lem:bootstrap_low_order_estimate} and the absorption condition  \eqref{T-max-lem-eq1}, then
	\[
	\int_{1}^{T}\|\nabla w(t)\|_{L^{\infty}(\mathbb{T}^{3})}\,\mathrm{d}t\leq C_{*}\mathcal{H}(0)^{\frac{7}{514}}.
	\]
\end{lem}	
\begin{proof}
Since $\nabla w\in L^{2}(0,T;L^{6}(\mathbb{T}^{3}))\cap L^{\infty}(0,T;L^{2}(\mathbb{T}^{3}))$, one has
\begin{align}\label{T-conve}
\|w\cdot\nabla w\|_{L^{5/2}((0,T)\times\mathbb{T}^{3})}
&\leq \|w\|_{L^{\infty}(0,T;L^{6}(\mathbb{T}^{3}))}\|\nabla w\|_{L^{5/2}(0,T;L^{30/7}(\mathbb{T}^{3}))}\nonumber\\
&\leq \|w\|_{L^{\infty}(0,T;L^{6}(\mathbb{T}^{3}))}\|\nabla w\|_{L^{2}(0,T;L^{6}(\mathbb{T}^{3}))}^{4/5}\|\nabla w\|_{L^{\infty}(0,T;L^{2}(\mathbb{T}^{3}))}^{1/5}\leq C_{*}.
\end{align}
And furthermore  \eqref{T-F2} in Lemma \ref{lem:particle_force_estimate} yields $F\in L^{6}(0,T;L^{18/5}(\mathbb{T}^{3}))$.

The next goal is to prove that
\begin{equation}\label{T-second-w}
\|e^{-\mu t}D^2w\|_{L^{5/2}(1,T;L^{5/2}(\mathbb T^3))}
\leq C_* .	
\end{equation}
Choose a smooth cutoff function 
 $\chi(t)$ satisfying $\chi(t)=0, t\in[0,1/2],$ and
$\chi(t)=1, t\in[1,\infty).$
Moreover, $\chi$ varies smoothly in the interval $(1/2,1)$.
Therefore,
$
\operatorname{supp}\chi'\subset [1/2,1].
$
The reason for introducing this cut-off function is that we only need
to estimate $D^2w$ on the interval $[1,T]$. If we directly apply
Lemma \ref{T-max-lem} to $w$, the initial value $w(0)$ may cause difficulties.
Hence, we define
$
\overline w:=\chi w, 
$
then
$
\overline{w}(0)=\chi(0)w(0)=0,
$
thus the truncated function $\overline w=\chi w$ has zero initial
data, which is convenient for applying the parabolic maximal regularity
estimate.
Furthermore, since
$
\chi(t)=1, t\geq 1,
$
we have
\[
\overline w=w,
\qquad
D^2\bar w=D^2w,
\qquad t\in[1,T],
\]
thus  it is sufficient to estimate $\chi w$, which immediately gives the
estimate for $w$ on $[1,T]$.\\
Since $w$ satisfies 
\begin{equation}\label{T-w-1}
\partial_t w-\rho_c^{-1}\Delta w
=
\mathbb{P}\left(
\rho_c^{-1}F-\frac{\rho}{\rho_c}w\cdot\nabla w
\right)
+\mathbb{P}(a_\rho\partial_t w),
\qquad
F=j_g-n_gw,
\end{equation}
multiplying the equation \eqref{T-w-1} by $\chi$ gives
\begin{equation}\label{T-chi w}
\chi	\partial_t w-\chi\rho_c^{-1}\Delta w
=
\chi\mathbb{P}\left(
\rho_c^{-1}F-\frac{\rho}{\rho_c}w\cdot\nabla w
\right)
+\chi\mathbb{P}(a_\rho\partial_t w).
\end{equation}
Since $\chi=\chi(t)$ depends only on time, we have
\[
\chi\Delta w=\Delta(\chi w), \qquad \chi	\partial_t w=\partial_t (\chi w)-\chi' w.
\]
and \[
\chi a_\rho\partial_t w
=
a_\rho\partial_t(\chi w)-a_\rho\chi'w,
\]
\[
\chi  \mathbb{P}(a_\rho\partial_t w)
=
\mathbb{P}(a_\rho\partial_t(\chi w))-\mathbb{P}(a_\rho\chi'w),
\]
then   \eqref{T-chi w} can be rewritten as an equation for
$\overline w$:
\begin{align*}
\partial_t \overline w-\rho_c^{-1}\Delta\overline w
&=G_{1}+G_{2}+G_{3}+G_{4},
\end{align*}
\noindent where
\begin{align}\label{T-G1-G4}
	G_1 = \chi \mathbb{P}\big(\rho_c^{-1} F\big),\qquad 
		G_2 = -\chi \mathbb{P}\left(\frac{\rho}{\rho_c} w\cdot\nabla w\right),\nonumber\\
		G_3 = \mathbb{P}\big(a_\rho \partial_t \bar{w}\big),\qquad 
		G_4 = \chi' w - \mathbb{P}\big(a_\rho \chi' w\big).
\end{align}
We first estimate the terms on the right-hand side.
By  the Brinkman force $F\in L^{6}(0,T;L^{18/5}(\mathbb{T}^{3}))$, the boundedness of the Leray
projection on $L^{5/2}(\mathbb T^3)$, and the finite measure
of $\mathbb T^3$, we have
\begin{align}\label{T-weightG1}
\|e^{-\mu t}G_1\|_{L^{5/2}(0,T;L^{5/2}(\mathbb{T}^{3}))}
\leq
\|F\|_{L^{6}(0,T;L^{18/5}(\mathbb{T}^{3}))}\|e^{-\mu t}\|_{L^{15/7}(0,\infty)}
\leq C_*.
\end{align}
Similarly, using \eqref{T-conve}, we obtain
\begin{align}\label{T-weightG2}
\|e^{-\mu t}G_2\|_{L^{5/2}(0,T;L^{5/2}(\mathbb{T}^{3}))}
\leq C_*.
\end{align}
For $G_4$, since $\operatorname{supp}\chi'\subset[1/2,1]$,
the corresponding norm is controlled by the low-order
bounds in $X_T$. Consequently,
\begin{align}\label{T-weightG4}
\|e^{-\mu t}G_4\|_{L^{5/2}(0,T;L^{5/2}(\mathbb{T}^{3}))}
\leq C_*.
\end{align}
Notice that this estimate is taken over $(0,T)$,
rather than $(1,T)$, since $G_4$ is supported in
$[1/2,1]$.

We now apply the weighted maximal parabolic regularity
estimate \eqref{T-max-lem-eq4} to
\eqref{T-G1-G4}. The term involving
$G_3$ is absorbed into the left-hand side by the
absorption condition \eqref{T-max-lem-eq1}.
More precisely, the smallness condition on
$\|a_\rho\|_{L^\infty((0,T)\times\mathbb{T}^{3})}$ ensures that
\[
\begin{aligned}
&\|e^{-\mu t}\partial_t\overline w\|_
{L^{5/2}(0,T;L^{5/2}(\mathbb{T}^{3}))}
+
\|e^{-\mu t}D^2\overline w\|_
{L^{5/2}(0,T;L^{5/2}(\mathbb{T}^{3}))}\leq
C_*
\sum_{i=1,2,4}
\|e^{-\mu t}G_i\|_
{L^{5/2}(0,T;L^{5/2}(\mathbb{T}^{3}))}.
\end{aligned}
\]
Combining this with \eqref{T-weightG1}--\eqref{T-weightG4}, we obtain
\begin{align}\label{T-second W}
\|e^{-\mu t}D^2w\|_
{L^{5/2}(1,T;L^{5/2}(\mathbb{T}^{3}))}
\leq C_*.
\end{align}
where we use $\overline w=w$ for $t\geq1$, which proves  \eqref{T-second-w}.

Now we use the Gagliardo--Nirenberg inequality
\begin{equation}\label{T-nabla h}
\|\nabla h\|_{L^p(\mathbb{T}^{3})}
\le
C\|D^2h\|_{L^r(\mathbb{T}^{3})}^{\alpha}\|h\|_{L^2(\mathbb{T}^{3})}^{1-\alpha}
+
C\|h\|_{L^2(\mathbb{T}^{3})},
\qquad
\frac1p
=
\frac56
+
\alpha\left(\frac1r-\frac76\right).
\end{equation}
Taking
$
r=\frac52,
~
\alpha_{1}=\frac9{10},
$
we obtain
$
p
=
\frac{300}{43}
>
6.
$
By using $\rho(t,x)\geq \rho_*>0$ and \eqref{T-H-decay}, one has
\begin{equation}\label{T-w-2}
\|w(t)\|_{L^2(\mathbb{T}^{3})}
\le
C_*\mathcal{H}(0)^{1/2}e^{-\lambda t/2}.
	\end{equation}
Substituting \eqref{T-second-w} and \eqref{T-w-2} into \eqref{T-nabla h}, choosing
$
0<\mu<\frac{\lambda}{18},
$
and applying H\"{o}lder's inequality in time, we obtain
\begin{equation}\label{T-nabla w}
\|\nabla w\|_{L^{5/2}(1,T;L^{300/43}(\mathbb{T}^{3}))}
\le
C_*\mathcal{H}(0)^{1/20},
\end{equation}
and we further get 
\begin{align}\label{T-conve term}
\|w\cdot\nabla w\|_{L^{5/2}(1,T;L^{100/31}(\mathbb{T}^{3}))}&\leq \|w\|_{L^{\infty}(1,T;L^{6}(\mathbb{T}^{3}))}\|\nabla w\|_{L^{5/2}(1,T;L^{300/43}(\mathbb{T}^{3}))}\nonumber\\
&\le
C_*\mathcal{H}(0)^{1/20},
	\end{align}
	then 
	\begin{equation}\label{T-conve-new-2}
	w\cdot\nabla w
	\in
	L^{5/2}(1,T;L^{100/31}(\mathbb T^3)).
	\end{equation}
By the embedding
$
L^{18/5}(\mathbb T^3)
\hookrightarrow L^{100/31}(\mathbb T^3)
$
and \eqref{T-F2}, we have
$
\|F\|_{L^6(1,T;L^{100/31}(\mathbb T^3))}\leq C_*.
$
Consequently, using H\"older's inequality in time,
\[
\begin{aligned}
&\|e^{-\mu t}G_1\|_
{L^{5/2}(1,T;L^{100/31}(\mathbb T^3))}
\leq
C_*\|e^{-\mu t}\|_{L^{15/7}(1,\infty)}
\leq C_*.
\end{aligned}
\label{T-G1-improved}
\]
Similarly, by \eqref{T-conve term},
\[
\|e^{-\mu t}G_2\|_
{L^{5/2}(1,T;L^{100/31}(\mathbb T^3))}
\leq C_*\mathcal H(0)^{1/20}.
\label{T-G2-improved}
\]
The contribution of $G_4$ is supported in $[1/2,1]$
and is again bounded by the low-order estimates.
Thus,
\[
\|e^{-\mu t}G_4\|_
{L^{5/2}(0,T;L^{100/31}(\mathbb T^3))}
\leq C_*.
\label{T-G4-improved}
\]
Applying the weighted maximal regularity estimate
\eqref{T-max-lem-eq4} once again, with the same
absorption argument for $G_3$, we conclude that
\begin{equation}\label{T-second-2-correct}
{
	\|e^{-\mu t}D^2w\|_
	{L^{5/2}(1,T;L^{100/31}(\mathbb T^3))}
	\leq C_*.
}
\end{equation}

We next take
$
p=\infty,
r=\frac{100}{31}
$
in \eqref{T-nabla h}, then $\alpha_2
=
\frac{250}{257}
<1,$
thus
\begin{align}
\|\nabla w(t)\|_{L^\infty(\mathbb T^3)}
&\leq
C
\|D^2w(t)\|_{L^{100/31}(\mathbb T^3)}^{\alpha_2}
\|w(t)\|_{L^2(\mathbb T^3)}^{1-\alpha_2}+
C\|w(t)\|_{L^2(\mathbb T^3)} .
\label{GN-second}
\end{align}
And by \eqref{T-w-2}, 
we obtain
\[
\|w(t)\|_{L^2(\mathbb T^3)}^{1-\alpha_2}
\leq
C_*
\mathcal H(0)^{(1-\alpha_2)/2}
e^{-\lambda(1-\alpha_2)t/2}.
\]
Now we rewrite
\[
\|D^2w(t)\|_{L^{100/31}(\mathbb T^3)}^{\alpha_2}
=
e^{\mu\alpha_2t}
\left(
\|e^{-\mu t}D^2w(t)\|_{L^{100/31}(\mathbb T^3)}
\right)^{\alpha_2},
\]
choosing
$
0<\mu<
\frac{\lambda(1-\alpha_2)}{2\alpha_2}=\frac{7\lambda}{500},
$
such that
$
\frac{\lambda(1-\alpha_2)}2-\mu\alpha_2>0 .
$
Hence, integrating \eqref{GN-second} with respect to $t$ over $[1,T]$,  by using H\"{o}lder's inequality 
and \eqref{T-second-2-correct}, one obtains
\begin{align*}
\int_1^T
\|\nabla w(t)\|_{L^\infty(\mathbb T^3)}\,\mathrm{d}t
&\leq
C_*\mathcal H(0)^{(1-\alpha_2)/2}
\int_1^T
e^{-\left(
	\frac{\lambda(1-\alpha_2)}2-\mu\alpha_2
	\right)t}
\left(
\|e^{-\mu t}D^2w(t)\|_{L^{100/31}(\mathbb T^3)}
\right)^{\alpha_2}
\,\mathrm{d}t\\
&\quad+
C\int_1^T
\|w(t)\|_{L^2(\mathbb T^3)}\,\mathrm{d}t\\
&\leq C_*
\mathcal H(0)^{(1-\alpha_2)/2}=C_*\mathcal H(0)^{7/514}.
\end{align*}
This completes the proof of Lemma \ref{T-1-infty}.
\end{proof}	 

 Next, we give   $L^{1}
 (0,1;L^{\infty}(\mathbb{T}^{3}))$ estimate of $\nabla w $.
\begin{lem}\label{T-0-1}
	Let $w_0\in B^{1}_{4,2}(\mathbb{T}^3)$ and $\operatorname{div} w_0=0$. 
	If    $\|w_0\|_{B^{1}_{4,2}(\mathbb{T}^3)}$ and $\mathcal{H}(0)^{1/4}$ are sufficiently small, one has
	\begin{equation}\label{T-0-1-1}
	\|w\|_{L^\infty(0,1;B^{1}_{4,2}(\mathbb{T}^3))}
	+\|\partial_t w\|_{L^2(0,1;L^4(\mathbb{T}^3))}
	+\|D^2w\|_{L^2(0,1;L^4(\mathbb{T}^3))}
	\leq
	C_*\left(\|w_0\|_{B^{1}_{4,2}(\mathbb{T}^3)}+\mathcal{H}(0)^{1/4}\right).
	\end{equation}
Consequently,
\begin{equation}\label{T-0-1-2}
\int_0^1\|\nabla w(t)\|_{L^\infty(\mathbb{T}^3)}\,\mathrm{d}t
\leq
C_*\left(\|w_0\|_{B^{1}_{4,2}(\mathbb{T}^3)}+\mathcal{H}(0)^{1/4}\right).
\end{equation}
\end{lem}
\begin{proof}
For any $0<s\leq 1$, applying the maximal regularity estiamte \eqref{T-max-lem-eq2} in Lemma \ref{T-max-lem} with $(p,r)=(2,4)$ to \eqref{T-RNS}, yields
\begin{align*}
&\|\partial_{t}w\|_{L^{2}(0,s;L^{4}(\mathbb{T}^{3}))}+\|D^2
w\|_{L^{2}(0,s;L^{4}(\mathbb{T}^{3}))}\\
&\qquad\lesssim \|\rho_c^{-1}F-\frac{\rho}{\rho_c}w\cdot\nabla w\|_{L^{2}(0,s;L^{4}(\mathbb{T}^{3}))}+\|w_{0}\|_{B^{1}_{4,2}(\mathbb{T}^{3})}\\
&\qquad\lesssim\|F\|_{L^{2}(0,s;L^{4}(\mathbb{T}^{3}))}+\|w\cdot\nabla w\|_{L^{2}(0,s;L^{4}(\mathbb{T}^{3}))}
+\|w_0\|_{B^1_{4,2}(\mathbb T^3)}.
\end{align*}And
from the
standard trace embedding
$
W^{1,2}(0,s;L^4(\mathbb T^3))
\cap L^2(0,s;W^{2,4}(\mathbb T^3))
\hookrightarrow
C([0,s];B^1_{4,2}(\mathbb T^3)),
$
we have
 \begin{align*}
\|w\|_{L^\infty(0,s;B^1_{4,2}(\mathbb T^3))}
\lesssim&
\|w_0\|_{B^1_{4,2}(\mathbb T^3)}
+\|\partial_t w\|_{L^2(0,s;L^4(\mathbb T^3))}
+\|D^2w\|_{L^2(0,s;L^4(\mathbb T^3))},
\end{align*}
therefore
\begin{align}\label{T-max-con}
&\|w\|_{L^\infty(0,s;B^1_{4,2}(\mathbb T^3))}
+\|\partial_t w\|_{L^2(0,s;L^4(\mathbb T^3))}
+\|D^2w\|_{L^2(0,s;L^4(\mathbb T^3))}
\nonumber\\
&\qquad\lesssim\|F\|_{L^{2}(0,s;L^{4}(\mathbb{T}^{3}))}+\|w\cdot\nabla w\|_{L^{2}(0,s;L^{4}(\mathbb{T}^{3}))}
+\|w_0\|_{B^1_{4,2}(\mathbb T^3)}.
\end{align}	
Next, we estimate $\|F\|_{L^{2}(0,s;L^{4}(\mathbb{T}^{3}))}$ and $\|w\cdot\nabla w\|_{L^{2}(0,s;L^{4}(\mathbb{T}^{3}))}$ on the right hand sides of \eqref{T-max-con}.
By the method of characteristic, for $0\leq t\leq 1$, we have
	\[
	|Z(0;t,y,z)|
	\geq e^t|z|-e^t\|w\|_{L^1(0,1;L^\infty(\mathbb{T}^{3}))}.
	\]
Along the phase-space characteristics, one has 
	\[
	g(t,y,z)
	=
	e^{3t}g_0(Y(0;t,y,z),Z(0;t,y,z)).
	\]
	Set
$
	L_{s}:=\|w\|_{L^1(0,s;L^\infty(\mathbb{T}^{3}))},~
	R_{s}:=2e(1+L_{s}).
	$
	When $|z|\leq R_{s}$, using $t\leq1$ and $g_0\leq \mathcal N_q$, we obtain
	\[
	\int_{|z|\leq R_{s}}(1+|z|)g(t,y,z)\,\mathrm{d}z
	\leq
	C\mathcal N_q(R_{s}^3+R_{s}^4).
	\]
	When $|z|>R_{s}$, we have
	\[
	|Z(0;t,y,z)|
	\geq |z|-eL_{s}
	\geq \frac{|z|}{2},
	\]
	and hence
	\[
	g(t,y,z)
	\leq
	C_q\mathcal N_q |z|^{-q}.
	\]
	Therefore,
	\[
	\begin{aligned}
	\int_{|z|>R_{s}}(1+|z|)g(t,y,z)\,\mathrm{d}z
	&\leq
	C_q\mathcal N_q
	\left(
	\int_{R_{s}}^\infty r^{2-q}\,\mathrm{d}r
	+
	\int_{R_{s}}^\infty r^{3-q}\,\mathrm{d}r
	\right)
	\\
	&\leq C_q\mathcal N_q .
	\end{aligned}
	\]
where $q>4$ and $R_{s}\geq1$. Combining with the above estimates  yields
	\begin{equation}\label{T-0-1-Linfty}
	\|n_g\|_{L^\infty((0,s)\times\mathbb T^3)}
	+
	\|j_g\|_{L^\infty((0,s)\times\mathbb T^3)}
	\leq
	C_q\mathcal N_q
	\left(
	1+\|w\|_{L^1(0,s;L^\infty(\mathbb{T}^{3}))}^4
	\right).
	\end{equation}	
	
For $0<s\leq 1$, define
\[
Y_s:=
\|w\|_{L^\infty(0,s;B^{1}_{4,2}(\mathbb{T}^{3}))}
+
\|\partial_t w\|_{L^2(0,s;L^4(\mathbb{T}^{3}))}
+
\|D^2w\|_{L^2(0,s;L^4(\mathbb{T}^{3}))} .
\]
On the bootstrap interval where $Y_s\leq 1$, by the embedding inequality
$
B^{1}_{4,2}(\mathbb{T}^{3})\hookrightarrow L^\infty(\mathbb{T}^{3}),
$
we have
\[
\|w\|_{L^1(0,s;L^\infty(\mathbb{T}^{3}))}\leq C\|w\|_{L^\infty(0,s;B^{1}_{4,2}(\mathbb{T}^{3}))}
\leq CY_s\leq C,
\]
therefore, there exists a constant $K_{\mathrm{loc}}$, depending
only on $q$ and $\mathcal N_q$, such that
	\begin{equation}\label{T-0-1-Linfty-1}
\|n_g\|_{L^\infty((0,s)\times\mathbb T^3)}
+
\|j_g\|_{L^\infty((0,s)\times\mathbb T^3)}
\leq K_{\mathrm{loc}},
\qquad 0<s\leq1.
\end{equation}
	In particular, the bound is uniform with respect to $s$.

Similarly to \eqref{T-F1}, we have
\[
\|F\|_{L^2(0,s;L^2(\mathbb{T}^{3}))}
\leq
K_{\mathrm{loc}}^{1/2}\mathcal H(0)^{1/2},\]	
and
\begin{align*}
\|F\|_{L^\infty((0,s)\times\mathbb T^3)}&\leq \|j_g\|_{L^\infty((0,s)\times\mathbb{T}^{3})}+\|n_g\|_{L^\infty((0,s)\times\mathbb{T}^{3})}\|w\|_{L^\infty(0,s;L^\infty(\mathbb{T}^{3})) }\\
&\leq
CK_{\mathrm{loc}}(1+Y_s)
\leq C_* .
\end{align*}
Using  H\"{o}lder inequality and  Cauchy--Schwarz inequality, we obtain
\begin{align}\label{T-F-L2}
\|F\|_{L^2(0,s;L^4(\mathbb{T}^{3}))}^2
&\leq
\|F\|_{L^\infty((0,s)\times \mathbb{T}^{3})}
\int_0^s\|F(t)\|_{L^2(\mathbb{T}^{3})}\,\mathrm{d}t\nonumber
\\
&\leq
\|F\|_{L^\infty((0,s)\times \mathbb{T}^{3})} s^{1/2}
\left(
\int_0^s\|F(t)\|_{L^2(\mathbb{T}^{3})}^2\,\mathrm{d}t
\right)^{1/2}\nonumber\\
&\leq
C_* 
\left(
\int_0^s\|F(t)\|_{L^2(\mathbb{T}^{3})}^2\,\mathrm{d}t
\right)^{1/2}\nonumber\\
&\leq
C_*\mathcal H(0)^{1/2},
\end{align}
therefore, 
\[
\|F\|_{L^2(0,s;L^4(\mathbb{T}^{3}))}
\leq
C_*\mathcal H(0)^{1/4}.
\]
Notice that
$
B^{1}_{4,2}(\mathbb{T}^{3})\hookrightarrow L^\infty(\mathbb{T}^{3}),$
$
W^{2,4}(\mathbb{T}^{3})\hookrightarrow W^{1,\infty}(\mathbb{T}^{3}),
$
and hence
\begin{align}\label{T-w}
\|w\cdot\nabla w\|_{L^2(0,s;L^4(\mathbb{T}^{3}))}
&\leq
C\|w\|_{L^\infty(0,s;L^\infty(\mathbb{T}^{3}))}
\|\nabla w\|_{L^2(0,s;L^{4}(\mathbb{T}^{3}))}\nonumber\\
&\leq
C\|w\|_{L^\infty(0,s;B^{1}_{4,2}(\mathbb{T}^{3}))}
\|w\|_{L^2(0,s;W^{2,4}(\mathbb{T}^{3}))}\nonumber\\
&\leq C Y_{s}^{2}.
\end{align}
Thus by using \eqref{T-max-con}, \eqref{T-F-L2}, \eqref{T-w} and \eqref{T-max-0-1},  we obtain 
\begin{equation}\label{T-YS}
Y_s \leq
C_0\left(
\|w_0\|_{B^{1}_{4,2}(\mathbb{T}^{3})}
+\mathcal H(0)^{1/4}
\right)
+
C_0Y_s^2,
\qquad
Y_s\leq1,
\qquad
0<s\leq1.
\end{equation}Set
$$
A_0:=
\|w_0\|_{B^{1}_{4,2}(\mathbb T^3)}
+\mathcal H(0)^{1/4}.
$$
Since \(Y_s\) is continuous in \(s\) and
$
Y_0=\|w_0\|_{B^{1}_{4,2}(\mathbb T^3)}
\le A_0,
$
we have
$
Y_0<2C_0A_0
$
provided \(C_0\ge1\).
Assume that the initial data $A_{0}$ is sufficiently small such that
$$
4C_0^2A_0\le\frac12,\qquad
2C_0A_0\le\frac12.
$$
We claim that
$$
Y_s<2C_0A_0,
\qquad 0< s\le1.
$$
By contradiction, suppose that this is false. By the continuity of \(Y_s\), there exists a first time \(s_*\in(0,1]\) such that
$
Y_{s_*}=2C_0A_0,
$
while
$
Y_s<2C_0A_0,
 0\le s<s_*.
$
In particular, the assumption \(2C_0A_0\le\frac12\) guarantees that
$
Y_s\le1, 0\le s\le s_*,
$
so that \eqref{T-YS} is applicable at \(s=s_*\). Hence, using \(4C_0^2A_0\le\frac12\), we obtain
$$
\begin{aligned}
Y_{s_*}
&\le C_0A_0+C_0Y_{s_*}^2\\
&=C_0A_0+C_0(2C_0A_0)^2\\
&=C_0A_0+4C_0^3A_0^2\le\frac32C_0A_0
<2C_0A_0.
\end{aligned}
$$
This contradicts the definition of \(s_*\), namely
$
Y_{s_*}=2C_0A_0.
$
Consequently, \(Y_s\) never reaches \(2C_0A_0\) on \([0,1]\), and hence
$
Y_s<2C_0A_0,
 0\le s\le1.
$
In particular,
$
Y_1\le2C_0A_0.
$

Finally,
\begin{align}\label{T-close}
\int_0^1\|\nabla w\|_{L^\infty(\mathbb{T}^{3})}\,\mathrm{d}t
&\leq C\int_0^1\| w\|_{W^{2,4}(\mathbb{T}^{3})}\,\mathrm{d}t\nonumber\\
&\leq
C\|w\|_{L^2(0,1;W^{2,4}(\mathbb{T}^{3}))}\nonumber\\
&\leq C(\|w\|_{L^2(0,1;L^{4}(\mathbb{T}^{3}))}+\|D^{2}w\|_{L^2(0,1;L^{4}(\mathbb{T}^{3}))})\nonumber\\
&\leq C_*\left(\|w_0\|_{B^{1}_{4,2}(\mathbb{T}^3)}+\mathcal{H}(0)^{1/4}\right),
\end{align}
which gives \eqref{T-0-1-2}.		
\end{proof}

Let $\delta>0$ be sufficiently small such that
$
\delta e^\delta<\frac19.
$
Define
\begin{align*}
	T^*:=\sup\Bigg\{0<T<\infty:\;&
	\int_0^T\|\nabla w(t)\|_{L^\infty(\mathbb T^3)}\,\mathrm{d}t<\delta,\quad X_T<
	2C_*\left(
	\|w_0\|_{H^1(\mathbb T^3)}
	+\mathcal H(0)^{1/2}
	\right)
	\Bigg\}.
\end{align*}
By Lemma \ref{T-0-1}, we have
\[
\int_0^1\|\nabla w(t)\|_{L^\infty(\mathbb T^3)}\,\mathrm{d}t
\leq C_*A_0.
\]
Moreover, by the low-order estimate and Lemma \ref{lem:bootstrap_low_order_estimate}, we have
\[
X_1\leq
C_*\left(
\|w_0\|_{H^1(\mathbb T^3)}
+\mathcal H(0)^{1/2}
\right)\leq \frac{1}{2}.
\]
Therefore, by choosing the initial data sufficiently small,
we obtain
\[
\int_0^1\|\nabla w(t)\|_{L^\infty(\mathbb T^3)}\,\mathrm{d}t
\leq\frac{\delta}{2}<\delta,
\]
and
\[
X_1\leq
C_*\left(
\|w_0\|_{H^1(\mathbb T^3)}
+\mathcal H(0)^{1/2}
\right)
<
2C_*\left(
\|w_0\|_{H^1(\mathbb T^3)}
+\mathcal H(0)^{1/2}
\right).
\]
Thus, both defining inequalities for $T^*$ hold strictly
at $T=1$.  By continuity with respect
to the time variable, they remain valid on a slightly
larger time interval, we conclude that $T^*>1.$

We next show that $T^*=\infty$.
For any $1<T<T^*$, all the estimates are performed on
the same interval $(0,T)$. In particular, the bootstrap
assumptions
\[
\int_0^T\|\nabla w(t)\|_{L^\infty(\mathbb T^3)}\,\mathrm{d}t<\delta,\qquad
X_T<
2C_*\left(
\|w_0\|_{H^1(\mathbb T^3)}
+\mathcal H(0)^{1/2}
\right),
\]
are available.
By Proposition \ref{T-prop-nf} and \eqref{T-jf},
we obtain uniform bounds for $n_g$ and $j_g$,
with constants independent of $T<T^*$.
Consequently, the constants appearing in
\eqref{T-ineq6} depend only on the initial data.
It follows that
\[
\mathcal H(t)\leq
\mathcal H(0)e^{-\lambda t},
\qquad 0\leq t<T^*,
\]
where
\[
\lambda:=
\frac{c_0}{
	1+R_0+
	2\|f_0\|_{L^1(\mathbb R^3;L^\infty(\mathbb T^3))}
}>0.
\]
Furthermore, Lemma
\ref{lem:bootstrap_low_order_estimate}
provides a strict improvement of the bootstrap bound
for $X_T$. In particular, there exists a positive margin
$\eta>0$, independent of $T<T^*$, such that
\[
X_T\leq
(1-\eta)
2C_*\left(
\|w_0\|_{H^1(\mathbb T^3)}
+\mathcal H(0)^{1/2}
\right).
\]
On the other hand, by Lemmas
\ref{T-1-infty}--\ref{T-0-1}, we have
\begin{align}\label{T-delta2}
\int_0^T\|\nabla w(t)\|_{L^\infty(\mathbb T^3)}\,\mathrm{d}t
\leq C_*\Big(
\|w_0\|_{B^1_{4,2}(\mathbb T^3)}
+\mathcal H(0)^{1/4}
+\mathcal H(0)^{7/514}
\Big)
\leq\frac{\delta}{2},
\qquad 1<T<T^*,
\end{align}
provided that the initial data $\|w_0\|_{B^1_{4,2}(\mathbb T^3)}$  and $\mathcal H(0)$ are sufficiently small.

Suppose, for contradiction, that $T^*<\infty$.
Passing to the limit as $T\rightarrow T^*$, the above
uniform estimates yield
$
\int_0^{T^*}\|\nabla w(t)\|_{L^\infty(\mathbb T^3)}\,\mathrm{d}t\leq\frac{\delta}{2}<\delta
$
and
\[
X_{T^*}\leq
(1-\eta)
2C_*\left(
\|w_0\|_{H^1(\mathbb T^3)}
+\mathcal H(0)^{1/2}
\right).
\]
By the continuity of the corresponding quantities with
respect to the time variable, both bootstrap inequalities
remain valid on a slightly larger time interval
$(0,T^*+\tau)$ for some $\tau>0$.
This contradicts the definition of $T^*$.
Therefore,
$
T^*=\infty.
$
This completes the proof of Theorem \ref{T-main thm}.

\section{Proof of Corollary \ref{T-M-cor}}\label{T-conver}
At first, we consider the convergence of $n_{f}(t,x)$ and $\rho(t,x)$.
Define the quantities in moving coordinates
\[\widetilde{n}(t, x) := n_f(t, x + U_\infty t), \qquad 
\widetilde{j}(t, x) := (j_f - n_f U_\infty)(t, x + U_\infty t).\]
Integrating the Vlasov equation $\eqref{T-eq1.1}_{1}$ with respect to $v$ yields
\begin{equation*}\label{T-cor-con}
\partial_t n_f + \operatorname{div}_x j_f = 0,
\end{equation*}
it futher follows that
\begin{equation}\label{T-cor-n}
\partial_t \widetilde{n} + \operatorname{div} \widetilde{j} = 0.
\end{equation}
For any  \(T>t\), one has
$$\widetilde{n}(T) - \widetilde{n}(t)=-\mathrm{div} \int_{t}^{T} \widetilde{j}(s)~\mathrm{d}s,$$
by using $\|\mathrm{div} G\|_{\dot{H}^{-1}(\mathbb{T}^{3})}\leq \|G\|_{L^{2}(\mathbb{T}^{3})}$ and  Cauchy-Schwarz inequality, one has 
\begin{align*}\label{T-N}
	\|(\widetilde{n}(T)-M_{f}) - (\widetilde{n}(t)-M_{f})\|_{\dot{H}^{-1}(\mathbb{T}^{3})}&=\|\tilde{n}(T) - \widetilde{n}(t)\|_{\dot{H}^{-1}(\mathbb{T}^{3})}\nonumber\\
	&\leq \int_t^T \|\widetilde{j}(s)\|_{L^{2}(\mathbb{T}^{3})} \, \mathrm{d}s\nonumber\\
	&=\int_t^T\|j_f - n_f U_{\infty}\|_{L^{2}(\mathbb{T}^{3})}\, \mathrm{d}s\nonumber\\
	&\leq \int_t^T \|n_{f}\|^{\frac{1}{2}}_{L^{\infty}(\mathbb{T}^{3})} \left(\int_{\mathbb{T}^{3}\times\mathbb{R}^3} |v - U_{\infty}|^2 f \, \mathrm{d}v\mathrm{d}x\right)^{\frac{1}{2}} \mathrm{d}s\nonumber\\
	 &\leq \sqrt{2N_{0}\mathcal{H}(0)}\int_t^T e^{-\frac{\lambda}{2} s}\,\mathrm{d}s \nonumber\\
	&\leq \frac{2\sqrt{2N_{0}\mathcal{H}(0)}}{\lambda} e^{-\frac{\lambda}{2} t},
\end{align*}
thus \(\{\widetilde{n}(t) - M_f\}_{t>0}\) is Cauchy sequence in \(\dot{H}^{-1}(\mathbb{T}^{3})\), and there exists a limit \(h_{\infty}\) such that $
\widetilde{n}(t) - M_f \to h_\infty ~ \text{in}~ \dot{H}^{-1}(\mathbb{T}^{3})$ as $t\rightarrow \infty.$
Define
$
n_\infty := M_f + h_\infty,
$
then
\begin{equation}\label{T-n}
\widetilde{n}(t) \to n_\infty \quad \text{in } \dot{H}^{-1}(\mathbb{T}^{3}).
\end{equation}
Returning to the original coordinates 
$
n_f(t,x) = \widetilde{n}(t, x - U_\infty t),
$
therefore
\[
{n_f(t,\cdot) \to n_\infty(\,\cdot\, - U_\infty t)} \quad \text{in } \dot{H}^{-1}(\mathbb{T}^{3}),
\]
and
\begin{equation}\label{T-H-1}
\|n_f(t,\cdot)-n_\infty(\,\cdot\,-U_\infty t)\|_{\dot{H}^{-1}(\mathbb{T}^{3})} \leq \frac{2\sqrt{2N_{0}\mathcal{H}(0)}}{\lambda}e^{-\frac{\lambda}{2} t}.
\end{equation}

We next consider the convergence of the fluid part.
At first, from $0<\rho_{*} \leq \rho \leq \rho^*<\infty$ and \eqref{T-H-decay}, we have
\begin{equation}\label{T-U}
\|u-U_\infty\|_{L^{2}(\mathbb{T}^{3})}^2\le \rho_*^{-1}\int_{\mathbb{T}^{3}} \rho|u-U_\infty|^2~\mathrm{d}x\le 2\rho_*^{-1}\mathcal{H}(0)e^{-\lambda t}.
\end{equation}
Now we set
\[\widetilde{\rho}(t, x) = \rho(t, x + U_{\infty} t), \qquad 
\widetilde{q}(t, x) = \rho(u - U_{\infty})(t, x + U_{\infty} t),\]
by using $\eqref{T-eq1.1}_{2}$, we obtain
\[\partial_t \widetilde{\rho} + \operatorname{div} \widetilde{q} = 0. \]
By \eqref{T-U}, we have
\[\|\widetilde{q}(t)\|_{L^{2}(\mathbb{T}^{3})}^2 \leq \rho^* \int_{\mathbb{T}^3} \rho |u - U_{\infty}|^2 \, \mathrm{d}x \leq 2\rho^* \mathcal{H}(0) e^{-\lambda t},\]
therefore, for  any \(T > t\), one obtains
\[\|\widetilde{\rho}(T) - \widetilde{\rho}(t)\|_{\dot{H}^{-1}(\mathbb{T}^{3})} \leq \int_t^T \|\widetilde{q}(s)\|_{L^{2}(\mathbb{T}^{3})} \, \mathrm{d}s \leq \frac{2\sqrt{2\rho^* \mathcal{H}(0)}}{\lambda} e^{-\frac{\lambda}{2} t}.
\]
Furthermore, by an entirely analogous argument with \eqref{T-n}, we deduce that
$
\widetilde{\rho}(t) \to \rho_\infty ~\text{in } \dot{H}^{-1}(\mathbb{T}^{3}),
$
and
\[
{\|\rho(t,\cdot)-\rho_\infty(\,\cdot\,-U_\infty t)\|_{\dot{H}^{-1}(\mathbb{T}^{3})} \leq \frac{2\sqrt{2\rho^* \mathcal{H}(0)}}{\lambda}e^{-\frac{\lambda}{2} t}}.
\]
In addition, integrating \eqref{T-cor-n} with respect to time \(t\) yields
\[
\widetilde{n}(t)-\widetilde{n}(0)=-\operatorname{div}\int_0^t \widetilde{g}(s)\,\mathrm{d}s,
\]
where $\widetilde{n}(0)=n_{f_{0}},$
hence
\[
\widetilde{n}(t)=n_{f_{0}}-\operatorname{div}\int_0^t \big(j_f-n_f U_\infty\big)(s,\,\cdot+U_\infty s)\,\mathrm{d}s.
\]
Since 
\[
\|\widetilde{j}(s)\|_{L^{2}(\mathbb{T}^{3})}\leq \sqrt{2N_{0}\mathcal{H}(0)}\,e^{-\frac{\lambda}{2} s},
\]
we have
\[
\int_0^\infty \|\widetilde{j}(s)\|_{L^{2}(\mathbb{T}^{3})}\,\mathrm{d}s<\infty,
\]
thus the time integral converges absolutely in $L^2(\mathbb{T}^{3})$.
As $t\to\infty$, we obtain
\[
{n_\infty(x) = n_{f_{0}}(x)-\operatorname{div}\int_0^\infty \big(j_f-n_f U_\infty\big)(s,\,\cdot+U_\infty s)\,\mathrm{d}s}.
\]
Similarly,
\[
{\rho_\infty(x) = \rho_{0}(x)-\operatorname{div}\int_0^\infty \rho\big(u- U_\infty\big)(s,\,\cdot+U_\infty s)\,\mathrm{d}s}.
\]



Finally, we prove the Wasserstein estimate. 
Since
\begin{align*}
W_1\big(f(t), n_\infty(\cdot-U_\infty t)\otimes \delta_{v=U_\infty}\big)
&\leq W_1\big(f(t), n_f(t)\otimes \delta_{v=U_\infty}\big) \\
&\quad + W_1\big(n_f(t)\otimes \delta_{v=U_\infty}, n_\infty(\cdot-U_\infty t)\otimes \delta_{v=U_\infty}\big)\\
&=:I_{1}+I_{2}.
\end{align*} For $I_{1}$,  by the Monge-Kantorovich duality for the $W_{1}$ distance, one obtains
\[
W_1\big(f(t), n_f(t)\otimes \delta_{v=U_\infty}\big) \leq \int_{\mathbb{T}^{3}\times\mathbb{R}^{3}} |v-U_\infty| f \,\mathrm{d}v \mathrm{d}x,
\]
then by using Cauchy--Schwarz inequality, one has
\begin{align*}
\int_{\mathbb{T}^{3}\times\mathbb{R}^{3}} |v-U_\infty| f~\mathrm{d}v\mathrm{d}x
&\leq \left(\int_{\mathbb{T}^{3}\times\mathbb{R}^{3}} f~\mathrm{d}v\mathrm{d}x\right)^{1/2} \left(\int_{\mathbb{T}^{3}\times\mathbb{R}^{3}} |v-U_\infty|^2 f~\mathrm{d}v\mathrm{d}x\right)^{1/2} \\
&= M_f^{1/2} \left(\int_{\mathbb{T}^{3}\times\mathbb{R}^{3}} |v-U_\infty|^2 f~\mathrm{d}v\mathrm{d}x\right)^{1/2}\\
&\leq  \sqrt{2M_f \mathcal{H}(0)}\, e^{-\frac{\lambda}{2} t},
\end{align*}
thus we obtain
\[
I_{1} \leq \sqrt{2M_f \mathcal{H}(0)}\,e^{-\frac{\lambda}{2} t}.
\]
For  $I_{2}$, we use the estimate
$
W_1(\mu,\nu) \leq  \|\mu-\nu\|_{\dot{H}^{-1}(\mathbb{T}^{3})},
$
and \eqref{T-H-1}, we obtain
\[
I_{2} \leq \frac{\sqrt{2N_{0}\mathcal{H}(0)}}{\lambda}\,e^{-\frac{\lambda}{2} t}.
\]
Therefore
\[
{W_1\big(f(t), n_\infty(\cdot-U_\infty t)\otimes \delta_{v=U_\infty}\big)
	\leq \left(\sqrt{2M_f \mathcal{H}(0)}+\frac{\sqrt{2N_{0}\mathcal{H}(0)}}{\lambda}\right)e^{-\frac{\lambda }{2}t}}.
\]
In conclusion, we have proved the Corollary \ref{T-M-cor}.

\section*{Acknowledgement}
Yunfei Su's research was partially supported by National Natural Science Foundation of
China $\#$12401284 and the China Postdoctoral Science Foundation under Grant Number $\#$2024M763024  and Fundamental Research Program of Shanxi Province
$\#$202403021212002. 
 Lei Yao's research was partially supported by National Natural Science Foundation of China  $\#$12571250.
\bigbreak

\section*{Declaration}
\noindent \textbf{Conflict of interest}
The authors declare that they have no conflict of interest.

\bigbreak

\noindent \textbf{Data availability}
No data was used for the research described in the article.

\bigbreak

%

\end{document}